\documentclass[11pt,reqno]{amsart}
\usepackage[T1]{fontenc}
\usepackage{lmodern,microtype}
\usepackage[letterpaper,margin=1in]{geometry}
\usepackage{amsmath,amssymb,amsthm,enumitem,xcolor}
\usepackage[hidelinks]{hyperref}
\usepackage{bookmark}
\hypersetup{pdftitle={Cancellation in mixed products of bifurcation currents},
  pdfauthor={Fabrizio Bianchi and Yan Mary He}}
\numberwithin{equation}{section}
\newtheorem{theorem}{Theorem}[section]
\newtheorem{proposition}[theorem]{Proposition}
\newtheorem{lemma}[theorem]{Lemma}
\newtheorem{corollary}[theorem]{Corollary}
\theoremstyle{definition}
\newtheorem{example}[theorem]{Example}
\theoremstyle{remark}

\newtheorem*{remark*}{Remark}
\newcommand{\C}{\mathbb C}
\newcommand{\D}{\mathbb D}
\newcommand{\PP}{\mathbb P}
\newcommand{\ddc}{dd^c}
\newcommand{\dist}{\operatorname{dist}}
\newcommand{\supp}{\operatorname{supp}}
\newcommand{\id}{\operatorname{id}}
\newcommand{\skewmap}{\mathcal F}
\newcommand{\arx}[1]{\href{https://arxiv.org/abs/#1}{arXiv:#1}}
\setlist[enumerate]{label=\textup{(\roman*)}}
\title[Cancellation for bifurcation currents]{Cancellation in mixed products of bifurcation currents}
\author{Fabrizio Bianchi}
\address{Dipartimento di Matematica, Universit\`a di Pisa, Largo Bruno Pontecorvo 5, 56127 Pisa, Italy}
\email{fabrizio.bianchi@unipi.it}

\author{Yan Mary He}
\address{Department of Mathematics, University of Oklahoma, Norman, OK 73019, USA}
\email{he@ou.edu}
\date{\today}


\begin{document}
\begin{abstract}
Let $f$ be a holomorphic family of rational maps of degree $d\ge2$
over a connected complex manifold $S$. Let $T_a,T_b$ be the activity
currents of two marked points and $W$ a wedge product of activity currents.
Assume that at least one of the marked points involved is critical.
We prove that if $W\wedge T_b=c\,W\wedge T_a\ne0$ on an open subset
of $S$ for some $c>0$, then $T_b=cT_a$ on all of $S$, $c$ is rational,
and $a,b$ are dynamically related. This cancellation theorem answers
a question of DeMarco, Mavraki and Ye.

For wedge products of maximal degree, we obtain a local rigidity criterion
for arbitrary marked points if the relative total variation satisfies
a H\"older-type bound on a set of non-exceptional parameters of positive
$(W\wedge T_a)$-measure.
The proof relies on a comparison at two different parameter scales and on quantitative
rigidity of local symmetries of the measure of maximal entropy.
A slicing argument then reduces the general case to that of maximal degree.
\end{abstract}
\maketitle

\section{Introduction}\label{sec:main}

Let $S$ be a connected complex manifold of dimension $r\ge1$ and
let $f=(f_t)_{t\in S}$ be a holomorphic family of rational maps of
fixed degree $d\ge2$. For a holomorphic marked point $i\colon S\to\PP^1$,
the activity current $T_i$ of $i$ is defined by
$T_i:=\lim_{n\to\infty}d^{-n}X_{i,n}^*\omega$, where $X_{i,n}(t):=f_t^n(i(t))$
and $\omega$ is the Fubini--Study form of mass one. It is a positive
closed $(1,1)$-current with continuous local potentials, whose support
is the set of parameters near which the sequence $(X_{i,n})$ is not
normal. When $i$ is a marked critical point, we also call $T_i$ its
bifurcation current; see \cite{DeM03,DF08,Ber13,Duj14,FG22}. As their potentials are continuous,
wedge products of these currents are well-defined in the sense of Bedford and Taylor \cite{BT82}.

A central problem at the intersection of complex and arithmetic dynamics
is to understand how dynamical relations between marked points are
reflected in their activity currents. In the context of the dynamical
Andr\'e--Oort problem of Baker and DeMarco \cite{BD13}, equidistribution
of parameters of small height can lead to proportionality of wedge products of
bifurcation currents. The question is whether such proportionality
forces a relation between the corresponding critical orbits.
For individual bifurcation currents, see
\cite[Question 2.4]{DeM18}. In higher-dimensional parameter spaces,
DeMarco, Mavraki and Ye
\cite[Question 1.9]{DMY26} ask whether two marked critical points are
dynamically related when their bifurcation currents, wedged with the
same $r-1$ bifurcation currents, give proportional non-zero measures.
We give an affirmative answer to this question and show that the common factors can in
fact be cancelled, even if the wedge products are not of maximal degree and the
proportionality is only known on an open subset of the parameter space.

The present work is also part of a series of papers in which
we adapt ideas from the dynamics of flows to holomorphic
dynamics, starting with our work on joining rigidity
\cite{BHJoin26} and subsequently developing methods of
dynamical regularization.
In \cite{BH26a}, inspired by the heat
regularization of F. Rodriguez Hertz, J. Rodriguez Hertz and Wu
\cite{RHRHW26}, we used regularization along inverse branches to establish
H\"older regularity on large sets for ergodic measures of large entropy
of holomorphic endomorphisms of $\PP^k$. In \cite{BH26b}, drawing
also on the wave regularization method of the second author, Wang and Yang
\cite{HWY26}, we developed a regularization method in
parameter space by separating the observation time from the regularization
time. We obtained quantitative estimates on the statistics and
transversality of marked orbits and a formula for the pointwise dimension
of wedge products of activity currents. Here we use these results and develop
a comparison at two different parameter scales, which allows us to
separate the contributions of the individual marked orbits.

\subsection{Cancellation of bifurcation currents}
For $t\in S$ and $x,y\in\PP^1$, set $F_t:=(f_t,f_t)$ and $F(t,x,y):=(t,F_t(x,y))$.
A \emph{dynamical relation} between marked points $a,b\colon S\to\PP^1$
is a proper closed analytic subset $X\subset S\times(\PP^1)^2$
containing the graph of $(a,b)$ and satisfying $F(X)\subseteq X$;
see \cite{DeM16}. We allow reducible sets.

\begin{theorem}\label{thm:main}
Fix $1\le h\le r$ and let $s_1,\ldots,s_{h-1},a,b$ be holomorphic
marked points, at least one of which is critical.
Set $W:=T_{s_1}\wedge\cdots\wedge T_{s_{h-1}}$,
with $W:=1$ if $h=1$. Assume that both $W\wedge T_a$ and
$W\wedge T_b$ are non-zero on $S$. Then the following conditions are equivalent.
\begin{enumerate}
\item There exist an open set $U\subset S$ and a constant $c>0$ such that
$W\wedge T_b=c\,W\wedge T_a\ne0$ on $U$.
\item The currents $T_a$ and $T_b$ are proportional on $S$ by a positive
rational constant.
\item The marked points $a$ and $b$ satisfy a dynamical relation.
\end{enumerate}
Moreover, if the above conditions hold, then the dynamical relation in \textup{(iii)}
can be chosen so that its fibers are finite unions of curves and, outside
a proper analytic subset of $S$, both coordinate projections of every
fiber are finite.
\end{theorem}

The main content of Theorem \ref{thm:main} is the implication
\textup{(i)} $\Rightarrow$ \textup{(iii)}. For $h=r$, this answers
\cite[Question 1.9]{DMY26}, which the authors formulated as a measure-theoretic
strengthening of the dynamical Andr\'e--Oort conjecture.
Baker and DeMarco \cite[Theorem 1.2]{BD13} considered families of
monic centered polynomials whose coefficients and marked critical
points depend polynomially on $t\in\C$. They proved that if all
active critical points have proportional bifurcation measures, then
any two of them are dynamically related. For quadratic rational maps,
DeMarco, Wang and Ye \cite[Theorem 1.2]{DWY15} proved that the two
bifurcation measures on the critically marked curve
$\operatorname{Per}_1(\lambda)^{\mathrm{cm}}$ are distinct for every
fixed-point multiplier $\lambda\ne0$. In the polynomial setting,
relations between marked orbits and their escape rates also play
a central role in the work of Favre and Gauthier on special curves and
polynomial dynamical pairs \cite{FG18,FG22}. For $h=1$, the implication
\textup{(i)} $\Rightarrow$ \textup{(iii)} gives a dynamical relation under
the hypothesis of \cite[Question 2.4]{DeM18}.

The non-vanishing assumption in Theorem \ref{thm:main} is essential
for the existence of a dynamical relation; see Example \ref{ex:zero}.
The condition $F(X)\subseteq X$ for the dynamical relation in the
conclusion cannot be strengthened to $F(X)=X$; see Example \ref{ex:forward}.
The proportionality constant is a ratio of projection degrees of a
periodic curve, but it need not be an integral power of $d$; see
Example \ref{ex:ratio}.

\subsection{A local criterion for arbitrary marked points}
When $h=r$, the mixed wedge products $W\wedge T_a$ and $W\wedge T_b$ in
Theorem \ref{thm:main} are measures. To prove the implication
\textup{(i)} $\Rightarrow$ \textup{(iii)} of Theorem \ref{thm:main},
we establish a criterion for arbitrary marked points, in which exact
proportionality is replaced by a local mass estimate on a set of positive
measure of non-exceptional parameters.

Let $s_1,\ldots,s_{r-1},a,b\colon S\to\PP^1$ be arbitrary holomorphic
marked points and set
\[
 T_*:=\bigwedge_{j=1}^{r-1}T_{s_j},\qquad
 \mu:=T_*\wedge T_a\qquad\text{and}\qquad \nu:=T_*\wedge T_b,
\]
with $T_*:=1$ if $r=1$. We use the terminology of Ji and Xie
\cite[Definition 1.6]{JX23a}, calling a rational map $f$ of degree $d$
\emph{exceptional} if it is a Latt\`es map or if $f\circ\pi=\pi\circ A$
for some non-constant rational map $\pi\colon\PP^1\to\PP^1$ and
$A\in\{z\mapsto z^d,z\mapsto z^{-d}\}$. For a signed measure $\eta$,
we denote by $|\eta|$ its total variation measure.
We denote by $B(t,u)$ the Euclidean ball of radius $u$ centered at
$t$ in local holomorphic coordinates.

\begin{theorem}
\label{thm:rate}
Let $s_1,\ldots,s_{r-1},a,b$ be holomorphic marked points.
Assume that there exists a measurable set $H\subset S$ with
$\mu(H)>0$ such that, for every $t\in H$, the map $f_t$ is
non-exceptional and there exist constants $c_t,\alpha_t>0$ and
$C_t\ge0$ such that
\begin{equation}\label{eq:rate}
 |\nu-c_t\mu|(B(t,u))\le C_t u^{\alpha_t}\mu(B(t,u))
 \qquad\text{for all sufficiently small }u>0 .
\end{equation}
Then the following hold.
\begin{enumerate}
\item There exists a constant $\kappa\in\mathbb Q_{>0}$ such that
$T_b=\kappa T_a$ and $\nu=\kappa\mu$ on $S$.
\item The points $a$ and $b$ satisfy a dynamical relation as in the
last assertion of Theorem \ref{thm:main}.
\item At every $t\in\supp\mu$ satisfying \eqref{eq:rate}, we have $c_t=\kappa$.
\end{enumerate}
\end{theorem}

In particular, suppose that $\nu=c\mu$ on an open set $U$, with
$c>0$, and that the set of non-exceptional parameters in $U$ has
positive $\mu$-measure. Taking $C_t=0$ in \eqref{eq:rate} gives
the proportionality and the dynamical relation in Theorem \ref{thm:main}
for arbitrary marked points in the case $h=r$.
More generally, if $\nu=g\mu$ on $U$ with $g$ positive and locally
H\"older continuous, under the same hypothesis on non-exceptional
parameters, then \eqref{eq:rate} holds with $c_t=g(t)$ at every
$t\in U$. Hence $g$ is constant on $U\cap\supp\mu$, even if
$U$ is disconnected.

The non-exceptionality assumption on $H$ in Theorem \ref{thm:rate}
is necessary in general; see Example \ref{ex:power}. If both $\mu$ and
$\nu$ are non-zero and at least one of the marked points is critical,
the set of exceptional parameters has zero $\mu$-measure. In this case,
the non-exceptionality assumption can be omitted.

We observe that our results concern arbitrary holomorphic families and
do not require an algebraic parameter space or arithmetic assumptions. For the
dynamical Andr\'e--Oort conjecture on algebraic curves, see Ji and Xie
\cite{JX23b}.

\subsection{Ideas of the proof}
To prove Theorem \ref{thm:main}, we establish the implications
\textup{(i)} $\Rightarrow$ \textup{(iii)} $\Rightarrow$ \textup{(ii)}
$\Rightarrow$ \textup{(i)}. The second implication follows from
Proposition \ref{prop:periodic}: using the positivity of line bundles
on periodic curves of bidegree $(p,q)$, we show that $uT_a+vT_b\ge0$
for integers $u,v$ with $uq+vp>0$, and deduce that $pT_a=qT_b$.
The last implication is immediate.

We now explain the main ideas in the proof of the implication
\textup{(i)} $\Rightarrow$ \textup{(iii)}, which relies on Theorem \ref{thm:rate}.
When $h=r$, the presence of an active marked critical point ensures
that the exceptional parameters have zero $\mu$-measure. Thus, under
\textup{(i)}, taking $C_t=0$ in \eqref{eq:rate} gives the desired conclusion.
For $h<r$, a slicing argument gives Zariski non-density of the joint
orbits on a non-empty open subset of $S$. Proposition \ref{prop:periodic}
then yields a global dynamical relation.

The main difficulty in proving Theorem \ref{thm:rate} is to separate
the contributions of $a$ and $b$ to $\mu$ and $\nu$, respectively,
from those of the common marked points $s_1,\ldots,s_{r-1}$.

\smallskip\noindent\textbf{Cancellation at two parameter scales.}
By \eqref{eq:rate} and differentiation of measures, we have $\mu|_H\ll\nu$.
After a common shift of the marked orbits, we can thus apply
\cite[Theorems 1.2 and 1.3 (a)]{BH26b} to both tuples at
$\mu$-almost every $t\in H$. All marked orbits have the Lyapunov
exponent $L$ of the measure of maximal entropy, the normalized
parameter derivatives converge to linearly independent covectors for
each tuple, and the pointwise dimension of both $\mu$ and $\nu$ is equal to
$r\log d/L$. We choose local coordinates whose coordinate vectors
$e_1,\ldots,e_r$ are dual to the limiting covectors associated with
$s_1,\ldots,s_{r-1},a$.

At the common parameter scale $e^{-Ln}$, we approximate the rescaled
measure $\mu$ by the tensor product of the rescaled restrictions of the
corresponding activity currents to the coordinate axes. After normalization of each factor by $d^n$, the pointwise dimension of $\mu$ gives $e^{o(n)}$ for the product of their masses (tested against fixed cutoffs). Since each of these masses is bounded above by $e^{o(n)}$, each must also be $e^{o(n)}$. This gives pointwise dimension $\log d/L$ for each restriction.

The limiting covector of $b$ need not vanish on the first $r-1$
coordinate directions. To suppress their contribution to the orbit
of $b$, we use the smaller scale $e^{-L\ell}$ in these directions and
$r_n=e^{-Ln+o(n)}$ in the last direction, where
$\ell=\lfloor(1+\sigma)n\rfloor$ for some small $\sigma>0$.
In the chosen coordinates, the parameter derivatives of the common
marked orbits along the last axis grow only subexponentially. This
allows us to iterate the common marked points up to time $\ell$ and
$a$ and $b$ up to time $n$. Using the H\"older continuity of the Green
potential, we approximate the rescaled measures $\mu$ and $\nu$,
multiplied by $d^{(r-1)\ell+n}$, by tensor products $C_n\otimes A_n$
and $C_n\otimes B_n$, respectively, with exponentially small errors
in a weak norm. Here $C_n$ accounts for the common marked points, while
$A_n$ and $B_n$ are the restrictions of $T_a$ and $T_b$ to the last
coordinate axis, rescaled and multiplied by $d^n$.

For $\sigma$ sufficiently small, the estimate \eqref{eq:rate} still
gives an exponentially small error after rescaling and normalization.
The mass of $C_n$ tested against a fixed cutoff is $e^{o(n)}$, so we
can cancel $C_n$ and conclude that $B_n-c_tA_n$ is exponentially small.

\smallskip\noindent\textbf{Quantitative rigidity and Zariski non-density.}
We choose the radii $r_n$ so that the rescaled orbit maps
\[
 H_n(w):=X_{a,n}(r_nwe_r)
 \qquad\text{and}\qquad K_n(w):=X_{b,n}(r_nwe_r)
\]
form normal families. By the cancellation estimate and the approximation
of $A_n$ and $B_n$ by pullbacks of the measure of maximal entropy $m$
of $f_t$, the discrepancy between $K_n^*m$ and $c_tH_n^*m$ is
exponentially small. A lower mass bound on a smaller disk along a
sequence of times with sublinear gaps ensures that every limit pair
$(h,k)$ along these times satisfies $k^*m=c_t h^*m\ne0$. Thus
$k\circ h^{-1}$ defines a local symmetry of $m$ near a suitable point
of the Julia set.

By \cite[Theorem 7.4]{JX23b}, the graph of this symmetry is contained
in a forward-invariant algebraic curve. We establish a quantitative
version of Levin's isolation theorem \cite[Theorem 1]{Lev90} (see also
\cite[Theorem 7.6]{JX23b}): using inverse branches, we amplify a small
displacement from the identity to a fixed size, at which qualitative
isolation and compactness give a uniform lower bound for the discrepancy
of the measures. For $(H,K)$ close to $(h,k)$, we then bound the distance
from $K(0)$ to the fiber over $H(0)$ of a fixed forward-invariant curve
by a constant times a positive power of the weak norm of
$K^*m-c_tH^*m$ (Proposition \ref{prop:alg}).

By compactness of the set of limit pairs, a finite union $\Gamma$ of
such curves suffices to approximate the joint orbit at an exponential
rate along the chosen times. Forward invariance and the sublinear gaps
extend this estimate to all sufficiently large times.

To show that the joint orbit eventually belongs to $\Gamma$, we use a recurrence estimate ensuring that distinct points in the fibers over the first marked orbit are separated at a polynomial scale. The points in these fibers
closest to the second marked orbit thus form an actual orbit. The positive
Lyapunov exponent along the second marked orbit rules out a non-zero,
exponentially decreasing distance between these two orbits.

\smallskip\noindent\textbf{Globalization.}
For $\mu$-almost every $t\in H$, some iterate of $(a(t),b(t))$ belongs
to an irreducible periodic curve. We show that the incidence space
parametrizing periodic curves of fixed bidegree and period is finite over
$S$. Requiring a curve to contain a given iterate of the pair defines a
closed analytic subset of this space, whose projection to $S$ is analytic.
Since $\mu(H)>0$ and $\mu$ gives no mass to proper analytic subsets,
one of the countably many components parametrizing generically
irreducible curves must project onto $S$. Taking suitable forward images
and a preimage of the resulting family of curves gives the required
dynamical relation (Proposition \ref{prop:periodic}).

\subsection{Organization of the paper}
Section \ref{sec:prelim} contains some preliminary results on activity
currents. In Section \ref{sec:periodic}, we establish a criterion for
dynamical relations and proportionality of activity currents.
In Section \ref{sec:statistics}, we study typical parameters for wedge products
of activity currents. Sections \ref{sec:comparison} and \ref{sec:rigidity}
are devoted to cancellation at two parameter scales and quantitative
rigidity of local symmetries, respectively. We combine these results
in Section \ref{sec:orbit} to prove Zariski non-density of joint orbits.
In Section \ref{sec:proofs}, we complete the proofs of the main results.
Section \ref{sec:examples} contains the examples mentioned above.

\subsection*{Acknowledgments.}
This work was supported by the ANR project TIGerS (ANR-24-CE40-3604)
and the MIUR Excellence Department Project awarded to the Department of
Mathematics of the University of Pisa (CUP I57G22000700001). The first
author is affiliated with the GNSAGA group of INdAM. The second author is
supported by the National Science Foundation (DMS-2554272) and the Simons
Foundation Travel Support for Mathematicians program.

\subsection*{AI Declaration.}
The mathematical ideas underlying this paper are due to the authors.
The work builds on the dynamical regularization methods developed in
\cite{BH26a,BH26b}, inspired by \cite{RHRHW26,HWY26}. We made use of AI tools, in particular ChatGPT (versions 6 to 6.3), to search the literature, explore
and check mathematical arguments, carry out preliminary reviews of proofs,
and draft, revise and reorganize the manuscript.

\subsection*{Note.}
We are posting this paper together
with its companion paper \cite{BH26b}, in which we develop the method of
dynamical regularization used here. We refer to the Note at the end of the Introduction of \cite{BH26b}
for a discussion of the overlap between the results of that paper and
those of the recent preprint \cite{JX26} by Z. Ji and J. Xie. We obtained the results of this paper and of \cite{BH26b} independently of \cite{JX26} and before its appearance.

In \cite[Theorem 1.3]{JX26}, Ji and Xie also establish a non-degeneracy
criterion for mixed wedge products of bifurcation currents in algebraic families
with non-exceptional geometric generic fibers. Their result answers
\cite[Question 1.10]{DMY26}, which is also a measure-theoretic
strengthening of the dynamical Andr\'e--Oort conjecture, and, for algebraic families whose image in
moduli space has dimension at least two, \cite[Question 2.4]{DeM18}.

\section{Preliminaries}\label{sec:prelim}

\subsection{Holomorphic families and activity currents}\label{sec:activity}

Let $S$ be a connected complex manifold of dimension $r\ge1$ and let
$f=(f_t)_{t\in S}$ be a holomorphic family of rational maps of
fixed degree $d\ge2$. We denote by $\pi_2\colon S\times\PP^1\to\PP^1$
the second projection and by $\omega$ the Fubini--Study form on
$\PP^1$, normalized by $\int_{\PP^1}\omega=1$. We set
$d^c:=\frac{i}{2\pi}(\bar\partial-\partial)$ and use the spherical
metric on $\PP^1$ and the induced product metrics. We write
$\dist$ for the corresponding distances, unless we explicitly work
in Euclidean coordinates. For $R>0$, we set
$\D_R:=\{z\in\C:|z|<R\}$ and $\D:=\D_1$.

For every $t\in S$, let $m_t$ be the equilibrium measure of $f_t$,
i.e., its unique measure of maximal entropy $\log d$ \cite{FLM83,Lyu83,Man83},
and let $L(t):=\int_{\PP^1}\log\|Df_t\|\,dm_t$ be its Lyapunov exponent. Recall that $f_t^*m_t=d\,m_t$ and
$\supp m_t=J(f_t)$.

Recall that, following the terminology of Ji and Xie
\cite[Definition 1.6]{JX23a}, a rational map $f$ of degree $d$ is
\emph{exceptional} if it is a Latt\`es map or if $f\circ\pi=\pi\circ A$
for some non-constant rational map $\pi\colon\PP^1\to\PP^1$ and
$A\in\{z\mapsto z^d,z\mapsto z^{-d}\}$. All exceptional rational maps
are postcritically finite (see also \cite{Zdu90}).

Consider the map $\skewmap\colon S\times\PP^1\to S\times\PP^1$ given by
$\skewmap(t,z):=(t,f_t(z))$. The Green current of the family (see \cite{Ber13,Duj14}) is the positive closed $(1,1)$-current
\[
 \mathcal T:=\lim_{n\to\infty}d^{-n}(\skewmap^n)^*\pi_2^*\omega .
\]
On a sufficiently small parameter ball $B$, it can be written as
\begin{equation}\label{eq:green-potential}
 \mathcal T=\pi_2^*\omega+\ddc G,
\end{equation}
where $G\colon B\times\PP^1\to\mathbb R$ is locally H\"older continuous.
We have
\begin{equation}\label{eq:green-invariance}
 \skewmap^*\mathcal T=d\mathcal T
 \qquad\text{and}\qquad
 \mathcal T|_{\{t\}\times\PP^1}=m_t .
\end{equation}
Here and below, pullbacks and restrictions of positive closed
$(1,1)$-currents with continuous local potentials are defined by
composing the potentials with the corresponding holomorphic maps.

Let $i\colon S\to\PP^1$ be a holomorphic marked point. For $n\ge0$, set
$X_{i,n}(t):=f_t^n(i(t))$ and $j_{i,n}(t):=(t,X_{i,n}(t))$.
The \emph{activity current} of $i$ is the positive closed $(1,1)$-current
\[
 T_i:=j_{i,0}^*\mathcal T
     =\lim_{n\to\infty}d^{-n}X_{i,n}^*\omega .
\]
Its support is the set of parameters near which the family
$(X_{i,n})_{n\ge0}$ is not normal. When $i$ is a marked critical
point, we call $T_i$ its \emph{bifurcation current}; see \cite{DeM03,DF08,Duj14}.
Since $j_{i,n}=\skewmap^n\circ j_{i,0}$, by
\eqref{eq:green-invariance} we have
\begin{equation}\label{eq:activity-invariance}
 j_{i,n}^*\mathcal T=d^nT_i .
\end{equation}
In particular, on $B$ we have
\begin{equation}\label{eq:activity-approximation}
 T_i=d^{-n}X_{i,n}^*\omega+\ddc(d^{-n}G\circ j_{i,n}).
\end{equation}
Thus $d^{-n}X_{i,n}^*\omega$ converges to $T_i$ with locally
uniformly convergent potentials. Moreover, $T_i$ has locally
H\"older continuous potentials. By \eqref{eq:activity-invariance}, we have
$T_{X_{i,q}}=d^qT_i$ for every $q\ge0$.

For $1\le p\le r$ and holomorphic marked points $i_1,\ldots,i_p$, the mixed
wedge product $T_{i_1}\wedge\cdots\wedge T_{i_p}$ is well-defined in the sense
of Bedford and Taylor \cite{BT82}. Recall that wedge products of positive
closed $(1,1)$-currents with continuous local potentials are
continuous under locally uniform convergence of the potentials
and that their trace measures give no mass to pluripolar sets.
In particular, $T_i\wedge T_i=0$ for $r\ge2$, since
$X_{i,n}^*\omega\wedge X_{i,n}^*\omega
=X_{i,n}^*(\omega\wedge\omega)=0$
and the potentials of $d^{-n}X_{i,n}^*\omega$ converge locally uniformly
by \eqref{eq:activity-approximation}. For marked critical points, see also \cite[Proposition 6.9]{DF08} and
\cite[Theorem 6.1]{Ga12}.
If $h\colon S'\to S$ is holomorphic, the activity current of the marked point
$i\circ h$ for the family $(f_{h(t)})_{t\in S'}$ is $h^*T_i$.

\subsection{Estimates for currents and measures}\label{sec:current-estimates}

For a signed measure $\tau$ on a domain $\Omega\subset\C^s$, we denote
its total variation measure by $|\tau|$ and set
\[
 \|\tau\|_{-2,\Omega}
 :=\sup\big\{|\langle\tau,\phi\rangle|:\phi\in C_c^\infty(\Omega),
              \ \|\phi\|_{C^2(\Omega)}\le1\big\}.
\]
Here the $C^2$ norm is taken in the Euclidean coordinates and the test
functions are real-valued.
For a scalar- or vector-valued function $u$ on $\Omega$, we denote
its supremum norm by $\|u\|_\Omega$. We use $\|\cdot\|$ for operator
norms of linear maps between the corresponding Hermitian spaces.
For a locally finite positive measure $\rho$, the pointwise dimension
at a point $t\in\supp\rho$ is
\[
 \dim_{\rm loc}\rho(t):=\lim_{u\to 0}\frac{\log\rho(B(t,u))}{\log u},
\]
whenever this limit exists. Throughout, balls in $S$ are Euclidean in local coordinates. The above limit is independent
of the choice of coordinates.

We will need the following lemma to compare the pullbacks of activity
currents with those of the equilibrium measure at a fixed parameter.

\begin{lemma}
\label{lem:freeze}
Let $B$ be a sufficiently small parameter ball, let
$K\Subset B$ be a compact set, let $\Omega\subset\C$ be a bounded
plane domain, and fix $t_0\in K$. Let $h\colon\Omega\to B$ be holomorphic with
$h(\Omega)\subset K$. For every marked point $i$ and every $n\ge0$, set
$g:=X_{i,n}\circ h$. There exist constants $C,\beta>0$, depending only on $K$, $G$
and $\Omega$, such that, for every $i$, $n$, $h$ and $t_0$ as above, we have
\[
 \|d^nh^*T_i-g^*m_{t_0}\|_{-2,\Omega}
 \le C\|h-t_0\|_\Omega^\beta .
\]
\end{lemma}

\begin{proof}
By \eqref{eq:green-invariance} and \eqref{eq:activity-invariance},
$d^nh^*T_i$ and $g^*m_{t_0}$ are the pullbacks of $\mathcal T$
by the maps $z\mapsto(h(z),g(z))$ and $z\mapsto(t_0,g(z))$,
respectively. Both maps pull back $\pi_2^*\omega$ to $g^*\omega$.
Thus \eqref{eq:green-potential} gives $d^nh^*T_i-g^*m_{t_0}=\ddc u$,
where $u(z):=G(h(z),g(z))-G(t_0,g(z))$.
Let $\beta>0$ be a H\"older exponent of $G$ on $K\times\PP^1$. Then
we have $\|u\|_\Omega\le C\|h-t_0\|_\Omega^\beta$. For every
$\phi\in C_c^\infty(\Omega)$ with $\|\phi\|_{C^2(\Omega)}\le1$, we have
\[
 \left|\int_\Omega\phi\,\ddc u\right|
 =\left|\int_\Omega u\,\ddc\phi\right|
 \le C_\Omega\|u\|_\Omega\le C'\|h-t_0\|_\Omega^\beta.\qedhere
\]
\end{proof}

\section{Dynamical relations and activity currents}\label{sec:periodic}

In this section, we prove the following criterion for the
existence of a dynamical relation and the proportionality of two activity
currents. We use the notation of Section \ref{sec:activity} and, for $t \in S$ and $x,y \in \mathbb P^1$, set
$F_t:=(f_t,f_t)$ and $F(t,x,y):=(t,F_t(x,y))$.
Recall that a \emph{dynamical relation} between marked points $a,b\colon S\to\PP^1$
is a proper closed analytic subset $X\subset S\times(\PP^1)^2$
containing the graph of $(a,b)$ and satisfying $F(X)\subseteq X$.
We allow $X$ to be reducible (see \cite{DeM16}).

\begin{proposition}\label{prop:periodic}
Let $a,b\colon S\to\PP^1$ be holomorphic marked points with non-zero activity
currents. Assume that the set $A$ of parameters $t \in S$ for which
the joint forward orbit of $(a(t),b(t))$ is not Zariski dense in
$(\PP^1)^2$ is not contained in any countable
union of proper analytic subsets of $S$.
Then the following hold.
\begin{enumerate}
\item There exists a dynamical relation $X$ between $a$ and $b$
whose fibers are finite unions of curves. Outside a proper analytic
subset of $S$, both coordinate projections of every fiber are finite.
\item There exist positive integers $p,q$ such that $pT_a=qT_b$ on $S$.
\end{enumerate}
\end{proposition}

The hypothesis on $A$ is satisfied in particular if $A$ contains
a set of positive measure for a wedge product of $r$ positive closed
$(1,1)$-currents with continuous local potentials, since such a
measure does not charge pluripolar sets.
It is also satisfied if there exists a dynamical relation $X$ between
$a$ and $b$. Indeed, choose $(t_0,z_0)\notin X$ and set
$E:=\{t\in S:(t,z_0)\in X\}$. For every $t\in S\setminus E$, the fiber
$X_t$ is a proper analytic subset of $(\PP^1)^2$, hence algebraic by
Chow's theorem. Since it contains the joint forward orbit of $(a(t),b(t))$,
we have $S\setminus E\subset A$. As $E$ is a proper analytic subset of $S$,
the hypothesis follows.

\subsection{Families of periodic curves}
\label{sec:finite}
For non-negative integers $p,q$ with $p+q>0$, let
$\mathcal P_{p,q}$ be the projective space of bihomogeneous polynomials of
bidegree $(p,q)$, where $p$ and $q$ are the degrees in the homogeneous
coordinates of the first and second factors of $(\PP^1)^2$, respectively.
For every integer $k\ge1$, we define the \emph{incidence space}
$\mathcal I_{k,p,q}$ by
\begin{equation}\label{eq:incidence}
 \mathcal I_{k,p,q}:=
 \{(t,[P])\in S\times\mathcal P_{p,q}:P\mid P\circ F_t^k\}.
\end{equation}
The divisibility condition is understood in homogeneous coordinates
and is independent of the choice of lifts. If $P$ is reduced (i.e.,
without repeated irreducible factors), it is equivalent to
$F_t^k(\{P=0\})\subseteq\{P=0\}$.

The incidence space $\mathcal I_{k,p,q}$ is a closed analytic subset
of $S\times\mathcal P_{p,q}$ with projective algebraic fibers over $S$.
Indeed, the divisibility condition is expressed by the vanishing of
minors of the matrix obtained by adjoining $P\circ F_t^k$ to the
matrix of multiplication by $P$ on polynomials of bidegree
$((d^k-1)p,(d^k-1)q)$. 
The finiteness of invariant curves of a fixed bidegree for
products of rational maps of the same degree was established,
with a uniform bound, by Pakovich \cite[Theorem 6.10]{Pak23}.
We give here a direct elementary argument sufficient for the
finiteness of the incidence projection.

\begin{lemma}\label{lem:incidence}
For all integers $k\ge1$ and $p,q\ge0$ with $p+q>0$, the projection
$\mathcal I_{k,p,q}\to S$ is finite.
\end{lemma}

\begin{proof}
The projection is proper by compactness of $\mathcal P_{p,q}$.
Since its fibers are projective algebraic sets, it suffices to show
that they are countable.

Fix $(t,[P])\in\mathcal I_{k,p,q}$ and let $C$ be an irreducible
component of $\{P=0\}$. Since $F_t^k$ is finite, all the forward
images of $C$ under $F_t^k$ are components of $\{P=0\}$.
Choose a coordinate projection $\pi_i$ which is non-constant on $C$.
Since $\pi_i\circ F_t^k=f_t^k\circ\pi_i$, it is also non-constant on
every forward image of $C$. Every point of $C$ whose projection is
periodic for $f_t$ is thus preperiodic for $F_t$: its orbit under
$F_t^k$ is contained in the intersection of finitely many curves with
finitely many fibers of $\pi_i$, and this intersection is finite.
In particular, $C$ contains infinitely many preperiodic points of $F_t$.

By B\'ezout's theorem, the number of intersection points of two distinct
irreducible curves of bounded bidegree is uniformly bounded. Thus $C$ is
determined among such curves by a finite subset of its preperiodic points.
Since the preperiodic points of $F_t$ form a countable set, there are only
countably many possibilities for $C$, and hence for $[P]$.
\end{proof}

\subsection{Dynamical relations}
\label{sec:select}
For every integer $n\ge0$, set
$Z_n(t):=(X_{a,n}(t),X_{b,n}(t))$.

\begin{lemma}\label{lem:sheet}
Under the assumptions of Proposition \ref{prop:periodic}, there exist integers
$j\ge0$ and $k,p,q\ge1$, an irreducible closed analytic subset
$Y\subset\mathcal I_{k,p,q}$ whose projection to $S$ is finite and
surjective, and a proper analytic subset $E\subset S$ with the following
properties.
\begin{enumerate}
\item For every $(t,[P])\in Y$, we have $P(Z_j(t))=0$.
\item Over $S\setminus E$, the projection $Y\to S$ is an unramified covering,
and each local holomorphic section $t\mapsto(t,[P_t])$ defines a family of
reduced irreducible curves $C_t:=\{P_t=0\}$ of bidegree $(p,q)$ satisfying
\begin{equation}\label{eq:periodic}
 F_t^k(C_t)=C_t \qquad\text{and}\qquad
 Z_{j+\ell k}(t)\in C_t \quad\text{for every }\ell\ge0.
\end{equation}
\end{enumerate}
\end{lemma}

\begin{proof}
We first work at individual parameters and then construct holomorphic
families of periodic curves.

\medskip\noindent\emph{Step 1. Periodic curves for individual parameters.}\enspace
Let $A'\subset A$ be the set of parameters for which neither $a(t)$
nor $b(t)$ is preperiodic. Since $T_a,T_b\ne0$, for $i=a,b$ and
integers $m>n\ge0$, the analytic sets
\[
 \{t\in S:X_{i,m}(t)=X_{i,n}(t)\}
\]
are proper: otherwise the activity current of $i$ would vanish.
Hence $A'$ satisfies the same hypothesis as $A$.

Fix $t\in A'$. By Noetherianity, the Zariski closures of the sets
$\{Z_n(t):n\ge j\}$ stabilize as $j\to\infty$. Their common value $Z\subsetneq(\PP^1)^2$ satisfies $F_t(Z)=Z$ and has
neither isolated points nor horizontal or vertical components, since
neither coordinate orbit has repeated entries.
As $F_t$ permutes the irreducible components, there exist integers
$j\ge0$ and $k\ge1$ and an irreducible curve $C$ containing $Z_j(t)$
such that $F_t^k(C)=C$. If $P$ is an irreducible equation of $C$,
we have $(t,[P])\in\mathcal I_{k,p,q}$ for some $p,q\ge1$.

\medskip\noindent\emph{Step 2. Holomorphic families of periodic curves.}\enspace
For every choice of integers $j\ge0$ and $k,p,q\ge1$, the set
\[
 \{(t,[P])\in\mathcal I_{k,p,q}:P(Z_j(t))=0\}
\]
is closed analytic and finite over $S$ by Lemma \ref{lem:incidence}.
Consider its irreducible components containing at least one point
$(t,[P])$ with $P$ irreducible. For each choice of $j,k,p,q$, there are
at most countably many such components. By Remmert's theorem, their
projections to $S$ are analytic subsets. The union of these projections over all
$j,k,p,q$ contains $A'$ by Step 1. Hence one of
these components, denoted by $Y$, projects onto $S$. We fix the
corresponding integers $j,k,p,q$. This gives \textup{(i)}.

The reducible locus in $\mathcal P_{p,q}$ is algebraic, as it is the
union of the images of finitely many multiplication maps. By the
choice of $Y$ and the finiteness of its projection, the image in $S$
of the reducible locus in $Y$ is a proper analytic subset. Enlarging
this subset if necessary, we obtain a proper analytic subset $E\subset S$
such that $Y\to S$ is an unramified covering over $S\setminus E$.
Every local holomorphic section of this covering defines a family of
reduced irreducible curves $C_t:=\{P_t=0\}$ containing $Z_j(t)$.
Since $P_t\mid P_t\circ F_t^k$ and $F_t^k$ is finite, we have
$F_t^k(C_t)=C_t$. This proves \eqref{eq:periodic} and concludes the proof.
\end{proof}

The following corollary gives part \textup{(i)} of Proposition \ref{prop:periodic}.

\begin{corollary}\label{cor:global-relation}
Under the assumptions of Proposition \ref{prop:periodic}, the marked points
$a$ and $b$ satisfy a dynamical relation with the fiber properties stated
in Proposition \ref{prop:periodic}~\textup{(i)}.
\end{corollary}

\begin{proof}
Let $j,k,p,q,Y,E$ be as in Lemma \ref{lem:sheet}. Set
\[
 Z:=\{(t,z)\in S\times(\PP^1)^2: P(z)=0\text{ for some }(t,[P])\in Y\}.
\]
Since $Y\to S$ is finite and surjective, the projection of the family of curves over $Y$
to $S\times(\PP^1)^2$ is proper, and hence $Z$ is analytic by Remmert's
theorem. For every $t\in S$, the fiber $Z_t$ is a non-empty finite union of curves,
contains $Z_j(t)$ by Lemma \ref{lem:sheet}~\textup{(i)}, and satisfies
$F_t^k(Z_t)\subseteq Z_t$ by \eqref{eq:incidence}. Set
\[
 W:=\bigcup_{h=0}^{k-1}F^h(Z) \qquad\text{and}\qquad X:=(F^j)^{-1}(W).
\]
Since $F$ is proper, $W$ is analytic by Remmert's theorem, and hence so
is $X$. Since $F(W)\subseteq W$ and $Z_j(t)\in W_t$ for every $t\in S$,
we have $F(X)\subseteq X$ and $X$ contains the graph of $(a,b)$.

As $F_t$ is finite and surjective, every fiber $X_t$ is a non-empty finite union of curves, so $X$ is proper.
By Lemma \ref{lem:sheet}~\textup{(ii)}, for $t\in S\setminus E$, both coordinate projections of $Z_t$ are finite.
Since $F_t$ acts coordinatewise by finite maps, this property is preserved
by taking images and inverse images, and hence holds for $X_t$.
This concludes the proof.
\end{proof}

\subsection{Proof of Proposition \ref{prop:periodic}}\label{sec:positive}

It remains to prove part \textup{(ii)}. Let $j,k,p,q,Y,E$ be as in
Lemma \ref{lem:sheet}. Fix an arbitrary $t_0\in S\setminus E$.
By Lemma \ref{lem:sheet}~\textup{(ii)}, choosing a local holomorphic
section of $Y\to S$ on a parameter ball $B\subset S\setminus E$
about $t_0$, we obtain a holomorphic family $(C_t)_{t\in B}$ of
reduced irreducible curves of bidegree $(p,q)$ satisfying
\eqref{eq:periodic}.

\medskip\noindent\textbf{Step 1. Positivity of linear combinations of activity currents.}\enspace
We show that, for every pair of integers $u,v$ such that $uq+vp>0$, we have
\[
 uT_a+vT_b\ge0 \quad\text{on }S\setminus E.
\]
Fix such a pair $u,v$ and set
$\mathcal C:=\{(t,z):t\in B,\ z\in C_t\}$. Denote by $\pi_1,\pi_2$
the coordinate projections and by $L$ the restriction to $\mathcal C$
of the line bundle $\pi_1^*\mathcal O(u)\otimes\pi_2^*\mathcal O(v)$.
Since the degrees of the two projections of $C_{t_0}$ are $q$ and $p$,
respectively, we have $\deg(L|_{C_{t_0}})=uq+vp>0$.
Since $C_{t_0}$ is irreducible, $L|_{C_{t_0}}$ is ample, so for $m$ sufficiently large, $L^m|_{C_{t_0}}$
is generated by its global sections and $H^1(C_{t_0},L^m|_{C_{t_0}})=0$. The projection
$\mathcal C\to B$ is proper and flat, since $\mathcal C$ is a
hypersurface in $B\times(\PP^1)^2$ defined by an equation
that is not identically zero on any fiber. By Grauert's theorem
and base change \cite[\S7]{Gra60}, after shrinking $B$, there exist
holomorphic sections $s_0,\ldots,s_M$ of $L^m$ on $\mathcal C$ generating
$L^m$ along $C_{t_0}$. By properness, we can further shrink $B$ so that
these sections have no common zero on $\mathcal C$.

Equip $L$ with the metric induced by the Fubini--Study metrics (and
their duals for negative powers) and set
\[
 \Phi:=[s_0:\cdots:s_M] \qquad\text{and}\qquad
 \varphi:=\frac{1}{2m}\log\sum_{i=0}^M\|s_i\|^2.
\]
Then $\Phi\colon\mathcal C\to\PP^M$ is holomorphic and $\varphi$ is
bounded on the part of $\mathcal C$ over each compact subset of $B$.
For every $n=j+\ell k$, $\ell\ge0$, the map
$\widehat Z_n\colon t\mapsto(t,Z_n(t))$ takes values in $\mathcal C$
by \eqref{eq:periodic}. In a local frame $e$ of $L$, writing
$s_i=h_i e^m$, we have $\varphi=m^{-1}\log\|h\|+\log\|e\|$,
where $h:=(h_0,\ldots,h_M)$. Taking $\ddc$ along $\widehat Z_n$,
we obtain
\[
 uX_{a,n}^*\omega+vX_{b,n}^*\omega+\ddc(\varphi\circ\widehat Z_n)
 =\frac1m(\Phi\circ\widehat Z_n)^*\omega_{\rm FS}\ge0,
\]
where $\omega_{\rm FS}$ is the Fubini--Study form on $\PP^M$
normalized to have mass one on a projective line.
Since $d^{-n}\varphi\circ\widehat Z_n\to0$ locally uniformly on $B$,
by \eqref{eq:activity-approximation} we obtain
\[
 uT_a+vT_b=\lim_{\ell\to\infty}\frac{1}{md^{j+\ell k}}
 (\Phi\circ\widehat Z_{j+\ell k})^*\omega_{\rm FS}\ge0.
\]
Since $t_0$ was arbitrary, this proves the desired inequality on $S\setminus E$.

\medskip\noindent\textbf{Step 2. Proportionality of the activity currents.}\enspace
For every integer $N\ge1$, the pairs $(1+Np,-Nq)$ and
$(1-Np,Nq)$ both satisfy $uq+vp=q>0$. By Step 1, on $S\setminus E$
we have
\[
 -\frac1N T_a\le pT_a-qT_b\le\frac1N T_a.
\]
Letting $N\to\infty$, we obtain $pT_a=qT_b$ on $S\setminus E$.
Since $T_a$ and $T_b$ have continuous local potentials, their trace
measures give no mass to the proper analytic set $E$, so the equality
holds on all of $S$. This concludes the proof of Proposition \ref{prop:periodic}.

\section{Typical parameters and moving targets}
\label{sec:statistics}
In this section, we recall the results of \cite{BH26b} on typical parameters and establish
a recurrence estimate for the discriminant values of forward-invariant algebraic curves.

\subsection{Transversality and pointwise dimension}\label{sec:restarts}
Let $i_1,\ldots,i_r$ be holomorphic marked points and assume that
$\rho:=T_{i_1}\wedge\cdots\wedge T_{i_r}\ne0$.
As in \cite[\S3.1]{BH26b}, after replacing the marked points by suitable iterates,
we may assume that their orbits avoid the critical set for $\rho$-almost every parameter.
We choose the same iterate $Q$ for all marked points. By \eqref{eq:activity-invariance},
the resulting currents and their wedge product satisfy
\begin{equation}\label{eq:shifted-products}
 \widetilde T_i=d^Q T_i
 \qquad\text{and}\qquad
 \widetilde\rho=d^{rQ}\rho.
\end{equation}
We retain the same notation for the new marked points and the associated currents and measures.
When working with finitely many tuples of marked points, we choose $Q$ simultaneously for all of them.

For a parameter $t$ at which the marked orbits avoid the critical set, set
\[
 P_{i,n}:=D_z f_t^n(i(t))
 \qquad\text{and}\qquad p_{i,n}:=\|P_{i,n}\|,
\]
where the norm is computed in the spherical metric. After fixing a unitary identification of
$T_{i(t)}\PP^1$ with $\C$ for each $i$, we regard the normalized parameter derivatives
$V_{i,n}:=P_{i,n}^{-1}\circ D_tX_{i,n}$ as elements of $T_t^*S$.

\begin{proposition}\label{prop:rows}
For $\rho$-almost every $t$, the following hold.
\begin{enumerate}
\item There exists a basis $V_{i_1},\ldots,V_{i_r}$ of $T_t^*S$ such that,
for every $i\in\{i_1,\ldots,i_r\}$, we have $p_{i,n}=e^{L(t)n+o(n)}$ and
$V_{i,n}=V_i+O(e^{-L(t)n+o(n)})$.
\item We have $\dim_{\rm loc}\rho(t)=r\log d/L(t)$.
\end{enumerate}
\end{proposition}

\begin{proof}
Part \textup{(i)} follows from \cite[Theorem 1.2 and (3.14)]{BH26b},
and part \textup{(ii)} from \cite[Theorem 1.3 (a)]{BH26b}, applied with $m=k=r$.
\end{proof}

In particular, at every parameter satisfying Proposition \ref{prop:rows}~\textup{(i)},
for each marked point $i$ and every $v\in\ker V_i$, we have
\[
 \|D_tX_{i,n}(v)\|
 =\|P_{i,n}(V_{i,n}-V_i)(v)\|
 \le e^{o(n)}\|v\|.
\]

\subsection{Avoidance of moving targets and \texorpdfstring{discriminant values}{discriminant values}}
\label{sec:targets}
We first establish a consequence of \cite[Proposition 2.4]{BH26b}.
The argument is similar to that of \cite[Lemma 3.1]{BH26b}.

\begin{lemma}
\label{lem:targets}
Fix $i\in\{i_1,\ldots,i_r\}$ and a holomorphic map
$w\colon U\to\PP^1$ on a parameter ball $U$. For every compact set
$K\Subset U$, there exists a constant $A>0$ such that, for
$\rho$-almost every $t\in K$ and all sufficiently large $n$, we have
\[
 \dist(X_{i,n}(t),w(t))\ge n^{-A}.
\]
\end{lemma}

\begin{proof}
Write $i=i_j$ and set $\mathcal A_n:=(X_{i_1,n},\ldots,X_{i_r,n})$.
Choose a ball $V$ with $K\Subset V\Subset U$ and a non-negative
function $\chi\in C_c^\infty(V)$ equal to one on $K$.
For every $0<u<1$, choose a Lipschitz function
$\phi_u\colon V\times(\PP^1)^r\to[0,1]$ equal to one when
$\dist(y_j,w(t))\le u$ and zero when $\dist(y_j,w(t))\ge 2u$,
with Lipschitz norm bounded by $Cu^{-1}$.
By the uniform H\"older continuity of the local potentials of $m_t$,
for some $\gamma>0$ we have
\[
 \int_{(\PP^1)^r}\phi_u(t,y)\,dm_t^{\otimes r}(y)
 \le m_t(B(w(t),2u))\le Cu^\gamma
\]
uniformly in $t\in V$. Applying \cite[Proposition 2.4]{BH26b} with
$p=0$ and $s=1$, we obtain
\[
 \rho\{t\in K:\dist(X_{i,n}(t),w(t))<u\}
 \le\int_V\chi(t)\phi_u(t,\mathcal A_n(t))\,d\rho(t)
 \le C(u^\gamma+u^{-1}e^{-cn})
\]
for some $C,c>0$. Taking $u=n^{-A}$ with $A\gamma>1$, the conclusion
follows from the Borel--Cantelli lemma.
\end{proof}

For a reduced algebraic curve $\Gamma\subset(\PP^1)^2$ with finite
coordinate projections, let $P$ be a reduced equation of bidegree $(p,q)$.
We call $x\in\PP^1$ a \emph{discriminant value} of $\Gamma$ if the binary
form $P(x,\cdot)$ has a multiple root, and denote by $\mathcal B(\Gamma)$
the set of discriminant values. If $q=1$, this set is empty. If $q\ge2$,
since the generic fiber of the first projection consists of $q$ distinct
points, $\mathcal B(\Gamma)$ is the zero set of the discriminant
$\operatorname{Disc}_Y P(X,Y)$ of $P$ with respect to $Y$, which is a
non-zero binary form of degree $2p(q-1)$.

The following corollary gives a recurrence estimate valid simultaneously for
all forward-invariant curves with finite coordinate projections.

\begin{corollary}\label{lem:avoid}
For $\rho$-almost every $t$, every marked point $i\in\{i_1,\ldots,i_r\}$,
and every reduced algebraic curve $\Gamma\subset(\PP^1)^2$ with finite
coordinate projections and $F_t(\Gamma)\subseteq\Gamma$, there exists a
constant $A>0$ such that, for every $w\in\mathcal B(\Gamma)$ and every
sufficiently large $n$, we have
$\dist(X_{i,n}(t),w)\ge n^{-A}$.
\end{corollary}

\begin{proof}
Fix a bidegree $(p,q)$ with $q\ge2$. By Lemma \ref{lem:incidence}, the
projection $\mathcal I_{1,p,q}\to S$ is finite. Thus, outside a proper
analytic subset of $S$, the curves parametrized by $\mathcal I_{1,p,q}$
are locally given by holomorphic families of equations $P_t$.
For each such family, set $\Delta(t,X):=\operatorname{Disc}_Y P_t(X,Y)$.
On the open set where $\Delta(t,\cdot)\not\equiv0$, its reduced zero set
is finite over the parameter domain. Hence, outside a further proper
analytic subset of this open set, its distinct roots are locally given
by holomorphic functions of $t$.

Outside a set of zero $\rho$-measure, the discriminant values
of all such curves are thus described by countably many holomorphic maps
on parameter balls. Applying Lemma \ref{lem:targets} on a compact
exhaustion of each ball and taking the maximum of the finitely many
exponents for each curve gives the conclusion.
\end{proof}

\section{Cancellation at two parameter scales}
\label{sec:comparison}
In this section, we use transversality of the marked orbits at two parameter scales
 to reduce the local comparison of two mixed measures to a comparison
 of the restrictions of $T_a$ and $T_b$ to a complex line.

\subsection{Comparison of parameter orbits}\label{sec:coords}

Let $s_1,\ldots,s_{r-1},a,b$ be holomorphic marked points and set
\[
 T_*:=\bigwedge_{j=1}^{r-1}T_{s_j},\qquad
 \mu:=T_*\wedge T_a\qquad\text{and}\qquad \nu:=T_*\wedge T_b,
\]
with $T_*:=1$ if $r=1$. Assume that $\mu,\nu\ne0$.
We apply the common shift of Section \ref{sec:restarts} to both tuples
and retain the same notation for the shifted points, currents and measures.

Write $i_j:=s_j$ for $1\le j<r$ and $i_r:=a$. We work in a chart of a
fixed countable atlas, centered at a parameter satisfying the conclusions
of Proposition \ref{prop:rows} for the tuple $(i_1,\ldots,i_r)$ with $\rho=\mu$.
We denote this parameter by $0$ and set $L:=L(0)$.

Let $e_1,\ldots,e_r$ be the basis dual to $V_{i_1},\ldots,V_{i_r}$, so that
$V_{i_j}(e_k)=\delta_{jk}$. Throughout this section, all constants may depend
on the fixed parameter and the chosen coordinates, and all $o(n)$ terms
are uniform over the indicated ranges of auxiliary variables.
We use $|\cdot|$ for the Euclidean norm of parameter vectors.

Fix $0<\sigma<1/3$ and set
\begin{equation}\label{eq:two-times}
 \ell:=\lfloor(1+\sigma)n\rfloor\qquad\text{and}\qquad g:=\sigma L.
\end{equation}
We will use the time $\ell$ for the common marked points and the time $n$
for $a$ and $b$.

\begin{lemma}\label{lem:scaleorbit}
Fix a marked point $i$ satisfying the estimates in Proposition
\ref{prop:rows}~\textup{(i)} at $0$. We omit the index $i$ in the notation.
Let $(R_n)$ and $(S_m)$ be positive sequences with $R_n=e^{-Ln+o(n)}$
and $S_m=e^{-Lm+o(m)}$. For $m\in\{n,\ell\}$, suppose that $h,h'$ satisfy
\begin{equation}\label{eq:scales}
 |h|,|h'|\le R_n,\qquad |Vh|,|Vh'|\le S_m,
 \qquad\text{and}\qquad
 |V(h-h')|\le
 \begin{cases}
 e^{-L\ell+o(n)}&m=n,\\
 0&m=\ell.
 \end{cases}
\end{equation}
Fix $0<\epsilon<1/4$ and set $k:=m-\lceil\epsilon n\rceil$.
Then the following hold.
\begin{enumerate}
\item Uniformly for $0\le j\le k$, we have
\[
 \dist(X_j(h),X_j(0)),\ \dist(X_j(h'),X_j(0))=o(1).
\]
\item We have $\dist(X_k(h),X_k(h'))\le Ce^{-gn}$.
\end{enumerate}
The estimates are uniform over $h,h'$ once the sequences $R_n,S_m$ and
the bound on $|V(h-h')|$ are fixed.
\end{lemma}

\begin{proof}
For $|z|\le e^{gn}$, set $h_z:=h'+z(h-h')$. By \eqref{eq:scales}, we have
$|h_z|\le R_+:=3e^{gn}R_n$ and $|Vh_z|\le S_+:=S_m+e^{gn}|V(h-h')|$.
Observe that $R_+=e^{-(1-\sigma)Ln+o(n)}$ and $S_+=e^{-Lm+o(n)}$.
Since $\sigma<1/3$, we obtain
\begin{equation}\label{eq:orbit-difference}
 \frac{R_+^2}{S_+}\le e^{-(1-3\sigma)Ln+o(n)}
 \qquad\text{and}\qquad
 \max_{j\le k}p_jS_+\le e^{-\epsilon Ln+o(n)}.
\end{equation}
We first control the orbits of $h_z$ uniformly for $|z|\le e^{gn}$.

In unitary spherical charts centered at $X_j(0)$, write $u_j$ for the
coordinate of $X_j(h_z)$ whenever it belongs to the chart. By Taylor expansion,
we have
\[
 u_{j+1}=A_ju_j+B_jh_z+Q_j(u_j,h_z),
\]
where $|A_j|=p_{j+1}/p_j$ and $|Q_j(u,h)|\le C(|u|+|h|)^2$ on a fixed
neighborhood of $(0,0)$, with $C$ independent of $j$. Indeed, the maps
in these charts have uniformly bounded second derivatives by compactness.
Write $D_j:=D_tX_j(0)$ in these charts. We have $D_{j+1}=A_jD_j+B_j$
and $u_0=D_0h_z+O(R_+^2)$.

By Proposition \ref{prop:rows}~\textup{(i)}, uniformly
for $0\le j\le k+1$, we have $p_j^{\pm1}=e^{\pm Lj+o(n)}$.
Moreover, for every vector $v$, we have $|D_jv|\le p_j|Vv|+e^{o(n)}|v|$.
Set $H_j:=R_++p_jS_+$. It follows that $|D_jh_z|\le M_nH_j$ for some
$M_n\ge1$ with $\log M_n=o(n)$.

\medskip\noindent\textbf{Claim.} For every $|z|\le e^{gn}$ and $0\le q\le k$, the coordinate $u_q$ is defined and satisfies
$|u_q|\le 2M_nH_q$.

\begin{proof}[Proof of the claim]
We argue by induction on $q$. By \eqref{eq:orbit-difference}, we have $\max_{j\le k}2M_nH_j=o(1)$,
so the Taylor estimates apply at each step. The assertion holds for $q=0$.
Assuming that it holds up to time $q-1$, we obtain
\[
 |u_q-D_qh_z|
 \le Cp_q\left(R_+^2+\sum_{j<q}\frac{(|u_j|+R_+)^2}{p_{j+1}}\right)
 \le e^{o(n)}p_q\left(R_+^2+S_+^2\sum_{j<q}\frac{p_j^2}{p_{j+1}}\right).
\]
For the second inequality, we used $\sum_{j\ge0}p_{j+1}^{-1}<\infty$,
which follows from $p_j=e^{Lj+o(j)}$ and $L>0$.
Using $p_j^{\pm1}=e^{\pm Lj+o(n)}$, we have
$\sum_{j<q}p_j^2/p_{j+1}\le e^{o(n)}p_q$. Since $H_q\ge p_qS_+$,
it follows that
\[
 \frac{|u_q-D_qh_z|}{H_q}
 \le e^{o(n)}\left(\frac{R_+^2}{S_+}+p_qS_+\right)=o(1)
\]
by \eqref{eq:orbit-difference}. Together with $|D_qh_z|\le M_nH_q$,
this completes the induction.
\end{proof}

Thus, uniformly for $|z|\le e^{gn}$ and $0\le j\le k$, we have
$\dist(X_j(h_z),X_j(0))=o(1)$. Since $h_0=h'$ and $h_1=h$, this proves \textup{(i)}.

The holomorphic function $z\mapsto u_k(h_z)$ is uniformly bounded on
the disk of radius $e^{gn}$. By Cauchy's estimate, its derivative is
bounded by $Ce^{-gn}$ on $[0,1]$. Integrating from $0$ to $1$ gives
\textup{(ii)}.
\end{proof}

\subsection{Comparison of mixed \texorpdfstring{wedge}{wedge} products}
Fix a joint H\"older exponent $0<\beta\le1$ for the Green potential $G$ near $0$.

\begin{lemma}\label{lem:weakproducts}
Fix $s\ge1$ and marked points $i'_1,\ldots,i'_s$ satisfying the estimates
in Proposition \ref{prop:rows}~\textup{(i)} at $0$. For each $1\le j\le s$,
take $m_j\in\{n,\ell\}$ and holomorphic maps $h_j,h'_j$ from
$\D_4^s$ into the parameter chart satisfying \eqref{eq:scales}
uniformly on $\D_4^s$, with $V=V_{i'_j}$ and $m=m_j$. Set
\[
 A_j:=d^{m_j}h_j^*T_{i'_j}\qquad\text{and}\qquad
 A'_j:=d^{m_j}(h'_j)^*T_{i'_j}.
\]
Then the following hold.
\begin{enumerate}
\item The mass $M_n$ on $\D_3^s$ of any wedge product of at most $s$ of these
currents satisfies $\log(1+M_n)=o(n)$.
\item For every $0<\gamma<\beta g$, there exists a constant $C>0$ such that,
for all sufficiently large $n$, we have
\[
 \left\|\bigwedge_{j=1}^s A_j-\bigwedge_{j=1}^s A'_j
 \right\|_{-2,\D_3^s}\le Ce^{-\gamma n}.
\]
\end{enumerate}
\end{lemma}

\begin{proof}
We first compare the potentials of a single pair, omitting the index $j$
and writing $i$ for the corresponding marked point. Fix $0<\epsilon<1/4$
and set $k:=m-\lceil\epsilon n\rceil$. By Lemma \ref{lem:scaleorbit}~\textup{(i)},
the images of $X_{i,k}\circ h$ and $X_{i,k}\circ h'$ lie in a fixed-size
spherical chart centered at $X_{i,k}(0)$ for all sufficiently large $n$.
On the product of this chart with a neighborhood of $0$, write
$\mathcal T=\ddc\mathcal G_k$, where the potentials $\mathcal G_k$
are the sums of $G$ and local potentials of $\omega$ and have uniformly
bounded $C^\beta$ norms.

By \eqref{eq:activity-invariance}, we have $A=\ddc u$ and $A'=\ddc u'$, where
\[
 u:=d^{m-k}\mathcal G_k\circ j_{i,k}\circ h
 \qquad\text{and}\qquad
 u':=d^{m-k}\mathcal G_k\circ j_{i,k}\circ h'.
\]
By Lemma \ref{lem:scaleorbit}~\textup{(ii)}, $|h-h'|\le2R_n=O(e^{-gn})$,
and the H\"older continuity of $\mathcal G_k$, we obtain
\[
 \|u\|_{\D_4^s}+\|u'\|_{\D_4^s}\le Ce^{\epsilon n\log d}
 \qquad\text{and}\qquad
 \|u-u'\|_{\D_4^s}\le Ce^{(\epsilon\log d-\beta g)n}.
\]
By the Chern--Levine--Nirenberg inequalities, the mass $M_n$ of a wedge product
of $p\le s$ factors satisfies $M_n\le Ce^{p\epsilon n\log d}$.
Since the currents are independent of $\epsilon$ and this estimate holds
for every fixed $0<\epsilon<1/4$, we obtain \textup{(i)}.

By a standard telescoping argument and integration by parts, using the
mass estimates in \textup{(i)}, we obtain
\[
 \left\|\bigwedge_{j=1}^s A_j-\bigwedge_{j=1}^s A'_j
 \right\|_{-2,\D_3^s}
 \le e^{o(n)}\sum_{j=1}^s\|u_j-u'_j\|_{\D_3^s}
 \le e^{(\epsilon\log d-\beta g)n+o(n)}.
\]
Choosing $\epsilon$ such that $\epsilon\log d<\beta g-\gamma$ gives \textup{(ii)}.
\end{proof}

We now apply Lemma \ref{lem:weakproducts} at the same scale in all directions
to determine the pointwise dimensions of the restrictions of the activity
currents to the coordinate lines.

For $1\le j\le r$, set $\iota_j(v):=ve_j$ and $\eta_j:=\iota_j^*T_{i_j}$.
We denote by $[\delta]$ the dilation $v\mapsto\delta v$. Fix
$\chi\in C_c^\infty(\D_2)$ with $0\le\chi\le1$ and $\chi=1$ on $\D_1$.
Set
\begin{equation}\label{eq:coordinate-masses}
 \delta_n:=e^{-Ln}\qquad\text{and}\qquad
 m_{j,n}:=d^n([\delta_n]^*\eta_j)(\chi).
\end{equation}

\begin{lemma}\label{lem:linemass}
For every $1\le j\le r$, the following hold.
\begin{enumerate}
\item As $n\to\infty$, we have $m_{j,n}=e^{o(n)}$.
\item We have $\dim_{\rm loc}\eta_j(0)=\log d/L$.
\end{enumerate}
\end{lemma}

\begin{proof}
Set $h(z):=\delta_n\sum_{j=1}^r z_je_j$ and $h'_j(z):=\delta_n z_je_j$.
Since $V_{i_j}(h-h'_j)=0$, condition \eqref{eq:scales} holds with $m=n$
for each pair $h,h'_j$. Applying Lemma \ref{lem:weakproducts}~\textup{(ii)}
and identifying the wedge product of currents depending on separate variables
with the corresponding tensor product (by approximation with smooth potentials),
we obtain
\[
 \bigl\|d^{rn}h^*\mu-\bigotimes_{j=1}^r
 \big(d^n[\delta_n]^*\eta_j\big)\bigr\|_{-2,\D_3^r}\le Ce^{-\gamma n}
\]
for some $C,\gamma>0$. Testing against $\prod_{j=1}^r\chi(z_j)$, we obtain
\[
 \prod_{j=1}^r m_{j,n}=d^{rn}\int_{\D_3^r}\prod_{j=1}^r\chi(z_j)\,d(h^*\mu)(z)
 +O(e^{-\gamma n}).
\]
Since $h$ is the composition of a fixed linear isomorphism and the dilation
by $\delta_n$, there exist constants $0<c_1<c_2$ such that
\[
 d^{rn}\mu(B(0,c_1\delta_n))
 \le d^{rn}\int_{\D_3^r}\prod_{j=1}^r\chi(z_j)\,d(h^*\mu)(z)
 \le d^{rn}\mu(B(0,c_2\delta_n)).
\]
By Proposition \ref{prop:rows}~\textup{(ii)}, both bounds are $e^{o(n)}$.
It follows that $\prod_{j=1}^r m_{j,n}=e^{o(n)}$.

On the other hand, applying Lemma \ref{lem:weakproducts}~\textup{(i)}
with $s=1$, $m=n$ and $h(v)=h'(v)=\delta_nve_j$, we obtain
$m_{j,n}\le e^{o(n)}$ for every $j$. Together with the estimate on the product,
this gives \textup{(i)}.

To prove \textup{(ii)}, fix $N_0\ge1$ such that $2e^{-LN_0}\le1$.
By \eqref{eq:coordinate-masses} and the choice of $\chi$, we have
\[
 d^{-(n+N_0)}m_{j,n+N_0}\le\eta_j(\D_{\delta_n})\le d^{-n}m_{j,n}.
\]
Hence, by \textup{(i)}, we have $\log\eta_j(\D_{\delta_n})=-n\log d+o(n)$.
Since $\delta_{n+1}/\delta_n=e^{-L}$, the conclusion follows by monotonicity
of the masses.
\end{proof}

\subsection{Cancellation on a disk}

We now shrink the first $r-1$ directions faster than the last one.
This allows us to approximate the two rescaled mixed measures by
 tensor products with a common factor. On the line
$\C e_r=\bigcap_{j<r}\ker V_{s_j}$, we compare the measures
$\alpha_r:=\eta_r=\iota_r^*T_a$ and $\beta_r:=\iota_r^*T_b$.

We retain the setting and notation of Section \ref{sec:coords}.

\begin{proposition}\label{prop:cancel}
Assume that
$b$ satisfies the estimates in Proposition \ref{prop:rows}~\textup{(i)} at $0$
and that there exist constants $c,\gamma>0$ and $C\ge0$ such that,
for all sufficiently small $u>0$, we have
\[
 |\nu-c\mu|(B(0,u))\le Cu^\gamma\mu(B(0,u)).
\]
For every positive sequence $r_n=e^{-Ln+o(n)}$, set
$A_n:=d^n[r_n]^*\alpha_r$ and $B_n:=d^n[r_n]^*\beta_r$.
Then there exist constants $C',\gamma'>0$ such that, for all
sufficiently large $n$, we have
\begin{equation}\label{eq:cancel}
 \|B_n-cA_n\|_{-2,\D_2}\le C'e^{-\gamma'n}.
\end{equation}
\end{proposition}

The freedom to choose $r_n$ will allow us to normalize the mass of $A_n$
in Section \ref{sec:exp}, using Lemma \ref{lem:linemass}~\textup{(ii)}.

\begin{proof}
\emph{Step 1. Comparison at two parameter scales.}\enspace
Choose $0<\sigma<1/3$ such that $(r-1)\sigma\log d<\gamma L$.
Let $\ell$ be as in \eqref{eq:two-times} and set $N:=(r-1)\ell+n$.
For $(z,w)\in\D_4^{r-1}\times\D_4$, set
\[
 h(z,w):=\delta_\ell\sum_{j<r}z_je_j+r_nwe_r
 \qquad\text{and}\qquad
 C_n:=\bigotimes_{j<r}\big(d^\ell[\delta_\ell]^*\eta_j\big),
\]
with the empty tensor product interpreted as one if $r=1$.
For each common marked point $s_j$, we take $m=\ell$ and compare $h$
with $h'_j(z,w):=\delta_\ell z_je_j$. By the choice of the basis,
we have $V_{s_j}h=V_{s_j}h'_j=\delta_\ell z_j$.
For $a$ and $b$, we take $m=n$ and compare $h$ with
$h'_r(z,w):=r_nwe_r$. We have $V_a(h-h'_r)=0$ and
$|V_b(h-h'_r)|=O(\delta_\ell)$, while the images of $h,h'_r$
under $V_a,V_b$ are of size $O(r_n)$.
Thus \eqref{eq:scales} holds for each pair, since $\delta_\ell/r_n\to0$.
Applying Lemma \ref{lem:weakproducts}~\textup{(ii)} to the two tuples,
as in the proof of Lemma \ref{lem:linemass}, we obtain, for some $C,\gamma_0>0$,
\begin{equation}\label{eq:two-scale-comparison}
 \|d^Nh^*\mu-C_n\otimes A_n\|_{-2,\D_3^r}\le Ce^{-\gamma_0 n}
 \qquad\text{and}\qquad
 \|d^Nh^*\nu-C_n\otimes B_n\|_{-2,\D_3^r}\le Ce^{-\gamma_0 n}.
\end{equation}

\medskip\noindent\emph{Step 2. Cancellation of the common factor.}\enspace
Since $\delta_\ell/r_n\to0$, we have $h(\D_2^r)\subset B(0,u_n)$,
where $u_n:=C_0r_n$ for some constant $C_0>0$.
By Proposition \ref{prop:rows}~\textup{(ii)}, we have
$d^{rn}\mu(B(0,u_n))=e^{o(n)}$. Hence, by hypothesis, we obtain
\[
 d^N|\nu-c\mu|(B(0,u_n))
 \le C d^{(r-1)(\ell-n)}u_n^\gamma d^{rn}\mu(B(0,u_n))
 \le e^{((r-1)\sigma\log d-\gamma L)n+o(n)}.
\]
By the choice of $\sigma$, this quantity decays exponentially.
Since $h$ is a biholomorphism onto its image, combining this estimate
with \eqref{eq:two-scale-comparison} gives, for some $C,\gamma_1>0$,
\[
 \|C_n\otimes(B_n-cA_n)\|_{-2,\D_2^r}\le Ce^{-\gamma_1 n}.
\]
Set $\chi_*:=\bigotimes_{j<r}\chi$, with $\chi$ as in \eqref{eq:coordinate-masses}.
Testing against $\chi_*\otimes\phi$, for $\phi\in C_c^\infty(\D_2)$
with $\|\phi\|_{C^2}\le1$, we obtain
\[
 C_n(\chi_*)|(B_n-cA_n)(\phi)|\le Ce^{-\gamma_1 n}.
\]
On the other hand, by Lemma \ref{lem:linemass}~\textup{(i)}, we have
$C_n(\chi_*)=\prod_{j<r}m_{j,\ell}=e^{o(n)}$.
Dividing by $C_n(\chi_*)$ and taking the supremum over $\phi$
concludes the proof.
\end{proof}

\section{Quantitative rigidity of local symmetries}\label{sec:rigidity}

Throughout this section, let $f$ be a non-exceptional rational map
of degree $d\ge2$ and let $m$ be its equilibrium measure.
Given a connected open set $U\subset\PP^1$ meeting $J(f)$, we call an
injective holomorphic map $\sigma\colon U\to\PP^1$ a \emph{local symmetry}
of $m$ if $\sigma^*m=c\,m|_U$ for some $c>0$.

The problem of determining when local symmetries of Julia sets
or equilibrium measures are induced by algebraic correspondences
was studied by Dujardin, Favre and Gauthier \cite{DFG23}
and further developed by Ji and Xie \cite{JX23a}.
By Levin's theorem \cite[Theorem 1]{Lev90}, see also
\cite[Theorem 7.6]{JX23b}, the identity is isolated among the local
symmetries on $U$ for the topology of local uniform convergence.
Moreover, by \cite[Theorem 7.4]{JX23b}, the graph of any local symmetry
is contained in an algebraic curve $\Gamma\subset(\PP^1)^2$ with finite
coordinate projections and $(f,f)(\Gamma)\subseteq\Gamma$.

A qualitative approximation result for asymptotic symmetries was
obtained in \cite[Theorem 7.7]{JX23b}.
Inverse branches and compactness arguments were also used in our
work on joining rigidity \cite{BHJoin26} to extract local holomorphic
relations and promote them to algebraic correspondences.
Here we use inverse branches to obtain a quantitative version of
the isolation of the identity and deduce a H\"older estimate for
the distance to the fibers of an algebraic correspondence.

\subsection{Quantitative isolation of the identity}
In this subsection, we work in an affine coordinate on $\PP^1$.

\begin{lemma}\label{lem:isol}
Let $U$ be a bounded disk meeting $J(f)$, let $V\Subset U$ be a disk,
and let $I\Subset(0,\infty)$ be a compact interval.
There exist constants $C,\varepsilon_0,\theta>0$ such that, for every
$c\in I$ and every holomorphic map $h\colon U\to\C$ with
$\|h-\id\|_U<\varepsilon_0$, we have
\[
 \|h-\id\|_V\le C\|h^*m-cm\|_{-2,U}^{\theta}.
\]
\end{lemma}

\begin{proof}
We use inverse branches to rescale $h-\id$ to a fixed size,
at which Levin's theorem gives a uniform lower bound for the discrepancy of the measures.

\medskip\noindent\emph{Step 1. Inverse branches.}\enspace
Choose a repelling periodic point $p\in U$ outside the forward orbits of the critical points
and let $\tilde f$ be an iterate fixing $p$. Denote by $g$ the inverse branch fixing $p$,
contracting on a neighborhood of the closure of a small disk $B\Subset U$ centered at $p$.
By density of the backward orbit of $p$ under $\tilde f$, there is an inverse germ $G$
of $\tilde f^r$ with $G(p)\in B\setminus\{p\}$. For $k$ large enough,
$g_1:=g^{r+k}$ and $g_2:=G\circ g^k$ are contracting inverse branches of the same iterate
$f^\ell=\tilde f^{r+k}$ on a neighborhood of $\overline B$, with disjoint images compactly contained in $B$.

Set $D:=d^\ell$, denote by $K\subset J(f)$ their compact limit set, and fix concentric disks
$K\subset B_0\Subset W\Subset B_1\Subset B_2\Subset B$ with $g_i(B)\Subset B_0$ for $i=1,2$.
For a word $w=i_1\cdots i_j\in\{1,2\}^j$, set $g_w:=g_{i_1}\circ\cdots\circ g_{i_j}$
and $\lambda_w:=|g_w'(p)|$, with $\lambda_\emptyset:=1$.
Note that $g_w^*m=D^{-j}m$ on $B$ by the identity $f^*m=dm$.
By contraction, Koebe distortion and Cauchy's estimates,
there exist constants $a,b\in(0,1)$ and $C>0$ such that, uniformly in $w$ and $i\in\{1,2\}$,
\begin{equation}\label{eq:rigid-scales}
 \lambda_w\le a^j,\quad \lambda_{wi}\ge b\lambda_w
 \qquad\text{and}\qquad
 |g_w'|\asymp\lambda_w,\quad |g_w''|\le C\lambda_w\quad\text{on }B_2.
\end{equation}
\par

\medskip\noindent\emph{Step 2. Control of the displacement on $K$.}\enspace
Set $u:=h-\id$ and $t:=\|u\|_K$. We may assume that
$0<t\le\|u\|_U<1$, since if $t=0$ we have $h=\id$ by the identity theorem.

Since $g_1,g_2$ have disjoint images and satisfy a uniform lower
Lipschitz bound on $\overline B_0$, the Bernoulli measure $\tau$ on $K$
satisfies $\tau(B(z,s))\le Cs^\alpha$ for some $\alpha>0$.
In particular, its positive Green potential on $U$ is continuous
on $\overline U$. Normalizing this potential, we obtain a continuous
function $v$ with $0<v\le1$ on $U$, harmonic outside $K$ and vanishing
on $\partial U$.
By the two-constants principle, applied to $\log|u|$
on $U\setminus K$, we obtain $\log|u|\le v\log t$ on $U$.
Indeed, this follows by applying the maximum principle to
$\log|u|-v\log t$. Thus, setting
$A:=(\min_{\overline V}v)^{-1}$, we have
\begin{equation}\label{eq:rigid-detection}
 \|u\|_V^A\le t.
\end{equation}

\medskip\noindent\emph{Step 3. Rescaling at a point of maximal displacement.}\enspace
Let $M>1$ be sufficiently large and take $\varepsilon_0<1/M$
sufficiently small depending on $M$.
Choose $x\in K$ such that $|u(x)|=t$. Along the address of $x$,
take the first prefix $w$ such that $\lambda_w\le Mt$.
Since $Mt<1$, the length $j$ of $w$ is positive and, by
\eqref{eq:rigid-scales}, we have
\begin{equation}\label{eq:rigid-stop}
 bMt\le\lambda_w\le Mt.
\end{equation}

The set $g_w(B_2)$ is contained in the convex disk $B_0$ and has
diameter at most $C\lambda_w$ by \eqref{eq:rigid-scales}.
By Koebe's theorem, $\dist(g_w(B_1),\partial g_w(B_2))\ge c_1\lambda_w$
for some uniform constant $c_1>0$.
By Cauchy's estimate on $B_0$, the oscillation of $u$ on $g_w(B_2)$
is bounded by $C_0\varepsilon_0\lambda_w$. Since $x\in g_w(K)$,
choosing $\varepsilon_0$ so that $C_0\varepsilon_0 M<1/2$, we obtain,
for every $z\in g_w(B_2)$,
\[
 |u(z)|\le t+C_0\varepsilon_0\lambda_w\le 3t/2<c_1\lambda_w,
\]
where the last inequality holds for $M$ sufficiently large.
Thus, for every $z\in g_w(B_1)$ the segment
joining $z$ and $h(z)$ is contained in $g_w(B_2)$.
In particular, the map $\sigma:=g_w^{-1}\circ h\circ g_w$
is well-defined and holomorphic from $B_1$ to $B_2$.
Integrating $(g_w^{-1})'$ along these segments and using
\eqref{eq:rigid-scales}, we obtain
$\|\sigma-\id\|_{B_1}\le Ct/\lambda_w\le C/(bM)$.
On the other hand, setting $y:=g_w^{-1}(x)\in K$ and using
\eqref{eq:rigid-scales} on the convex disk $B_2$, we have
\[
 t=|g_w(\sigma(y))-g_w(y)|\le C\lambda_w\|\sigma-\id\|_K
 \le CMt\|\sigma-\id\|_K.
\]
Hence, there exist constants $C_*,c_*>0$, independent of $M$ and $h$,
such that
\begin{equation}\label{eq:rigid-displacement}
 \|\sigma-\id\|_{B_1}\le C_*/M
 \qquad\text{and}\qquad
 \|\sigma-\id\|_K\ge c_*/M.
\end{equation}

\medskip\noindent\emph{Step 4. A uniform lower bound at the fixed scale.}\enspace
Since $W$ meets $J(f)$, by Levin's theorem there exists $r_L>0$
such that every local symmetry $\sigma$ on $W$ with
$\|\sigma-\id\|_W<r_L$ is the identity.
We now fix $M$ sufficiently large so that $C_*/M<r_L$ and, by
Cauchy's estimate, the first inequality in \eqref{eq:rigid-displacement}
implies $\|\sigma'-1\|_W\le1/2$. In particular, $\sigma$ is injective
on $W$. We fix $\varepsilon_0$ accordingly as in Step 3.

We claim that there exists $\kappa_M>0$ such that
\begin{equation}\label{eq:rigid-gap}
 \|\sigma^*m-cm\|_{-2,W}\ge\kappa_M
\end{equation}
for every $c\in I$ and every holomorphic map $\sigma$ on $B_1$
satisfying \eqref{eq:rigid-displacement}.
Otherwise, by Montel's theorem and compactness of $I$, we obtain a
limit pair $(\sigma_\infty,c_\infty)$ satisfying
\eqref{eq:rigid-displacement} and $\sigma_\infty^*m=c_\infty m$
on $W$, since $m$ has continuous local potentials.
By our choice of $M$, the map $\sigma_\infty$ is a local symmetry on
$W$ and hence is the identity. This contradicts
the second inequality in \eqref{eq:rigid-displacement}.

\medskip\noindent\emph{Step 5. Estimate of the original discrepancy.}\enspace
Set $\delta:=\|h^*m-cm\|_{-2,U}$ and $Q:=\log D/\log(1/a)$.
By the identity $g_w\circ\sigma=h\circ g_w$ and
the relation $g_w^*m=D^{-j}m$ on $B$, we have
\[
 D^{-j}(\sigma^*m-cm)=g_w^*(h^*m-cm)\quad\text{on }W.
\]
For $\varphi\in C_c^\infty(W)$, let $\psi$ be the extension by zero
of $\varphi\circ g_w^{-1}$ to $U$. By \eqref{eq:rigid-scales}
and the inverse function formula, we have
$\|\psi\|_{C^2}\le C\lambda_w^{-2}\|\varphi\|_{C^2}$. Hence
\[
 |\langle\sigma^*m-cm,\varphi\rangle|
 =D^j|\langle h^*m-cm,\psi\rangle|
 \le CD^j\lambda_w^{-2}\delta\|\varphi\|_{C^2}.
\]
Since $D^j=a^{-jQ}\le\lambda_w^{-Q}$ by \eqref{eq:rigid-scales},
taking the supremum over $\varphi$ with $\|\varphi\|_{C^2}\le1$
and using \eqref{eq:rigid-gap} and \eqref{eq:rigid-stop}, we obtain
\[
 0<\kappa_M\le C\lambda_w^{-(2+Q)}\delta
 \le C(bMt)^{-(2+Q)}\delta.
\]
Since $M$ is fixed, we have $t^{2+Q}\le C\delta$. Combining this
with \eqref{eq:rigid-detection}, we obtain
$\|h-\id\|_V^{A(2+Q)}\le C\delta$, which proves the lemma with
$\theta:=1/(A(2+Q))$.
\end{proof}

\subsection{Approximation by algebraic correspondences}
We now deduce from Lemma \ref{lem:isol} a quantitative estimate near
a pair of holomorphic maps with proportional non-zero pullbacks.
The same algebraic correspondence works for all sufficiently small
perturbations of the pair. For a curve $\Gamma\subset(\PP^1)^2$, we
write $\Gamma_x:=\{y:(x,y)\in\Gamma\}$.

\begin{proposition}\label{prop:alg}
Let $h,k\colon\D\to\PP^1$ be holomorphic and suppose
$k^*m=c h^*m\ne0$ for some $c>0$.
For every $0<R<1$, there exist a compact-open neighborhood
$\mathcal N$ of $(h,k)$, a fixed algebraic curve
$\Gamma\subset(\PP^1)^2$ with both projections finite and
$(f,f)(\Gamma)\subseteq\Gamma$, and constants $C,\xi>0$
such that for every $(H,K)\in\mathcal N$ with
$\delta:=\|K^*m-cH^*m\|_{-2,\D}\le1$, we have
\[
 \sup_{|z|\le R}\dist\big(K(z),\Gamma_{H(z)}\big)
 \le C\delta^\xi.
\]
\end{proposition}

In the proof of Proposition \ref{prop:alg}, we will use the following
elementary estimate of \L{}ojasiewicz type.

\begin{lemma}\label{lem:fiber-distance}
Let $\Gamma\subset(\PP^1)^2$ be an algebraic curve with finite
coordinate projections, defined by a reduced bihomogeneous polynomial
$P$ of bidegree $(p,q)$, with $p,q\ge1$. There exists $C>0$ such that,
for all $x,y\in\PP^1$, we have
\[
 \dist(y,\Gamma_x)\le C\|P(x,y)\|^{1/q},
\]
where $\|P(x,y)\|:=|P(X,Y)|$ for lifts $X,Y\in\C^2$ of $x,y$,
respectively, of Euclidean norm one.
\end{lemma}

\begin{proof}
Write
\[
 P(X,Y)=A_X\prod_{j=1}^q\ell_j(Y),
\]
where the $\ell_j$ are unit linear forms vanishing at $w_j\in\Gamma_x$,
counted with multiplicity. Since $P(X,\cdot)\not\equiv0$ and the
products of $q$ unit linear forms form a compact set of non-zero
polynomials, we have $|A_X|\asymp1$ uniformly in $X$ by compactness.
Denoting by $[\cdot,\cdot]$ the chordal distance, we obtain
\[
 \|P(x,y)\|=|A_X|\prod_{j=1}^q[y,w_j]
 \ge C^{-1}\min_{w\in\Gamma_x}[y,w]^q,
\]
which gives the conclusion by comparability of the chordal and
spherical distances.
\end{proof}

\begin{proof}[Proof of Proposition \ref{prop:alg}]
\emph{Step 1. Construction of the algebraic correspondence.}\enspace
Since $k^*m=c h^*m\ne0$, both maps are non-constant, and $h^*m$
has no atoms. We can thus choose $z_*\in\supp(h^*m)$ outside the
critical sets of $h$ and $k$. Let $A\Subset\D$ be a disk centered at
$z_*$ on a neighborhood of whose closure both maps are univalent,
with images in affine charts at $h(z_*)$ and $k(z_*)$, respectively.
The map $\sigma:=k\circ h^{-1}$ on $h(A)$ satisfies $\sigma^*m=cm$.
Since $h(z_*)\in J(f)$, by \cite[Theorem 7.4]{JX23b}, the graph of
$\sigma$ is contained in a forward-invariant algebraic curve
$\Gamma\subset(\PP^1)^2$ with finite coordinate projections.

\medskip
\noindent
\emph{Step 2. Reduction to the identity.}
Fix a disk $U\Subset h(A)$ centered at $h(z_*)$ in the chosen affine
coordinate. For all pairs $(H,K)$ sufficiently close to $(h,k)$ in
the compact-open topology, the maps $H,K$ are univalent on $A$ and
$\overline U\subset H(A)$. Here and in the following, $H^{-1}$ denotes the inverse of $H|_A$. The sets $H^{-1}(\overline U)$ are
contained in a fixed compact subset of $A$. Moreover, the maps
$\tau:=\sigma^{-1}\circ K\circ H^{-1}$
are well-defined on a neighborhood of $\overline U$ and converge
uniformly to the identity on $U$ as $(H,K)\to(h,k)$.

Since $\sigma^*m=cm$, we have $\tau^*m=c^{-1}(K\circ H^{-1})^*m$.
For $\phi\in C_c^\infty(U)$, let $\psi$ be the extension by zero of
$\phi\circ H$ from $H^{-1}(U)$ to $\D$. By Cauchy's estimates, we have
$\|\psi\|_{C^2}\le C\|\phi\|_{C^2}$ uniformly in $(H,K)$.
Changing variables by $H$, we obtain
\[
 \langle\tau^*m-m,\phi\rangle
 =c^{-1}\langle K^*m-cH^*m,\psi\rangle.
\]
Hence $\|\tau^*m-m\|_{-2,U}\le C\delta$. Fix a concentric disk
$V\Subset U$. Applying Lemma \ref{lem:isol} with proportionality
constant $1$, we obtain $\|\tau-\id\|_V\le C\delta^\theta$ for some
$\theta>0$.

Fix a closed disk $A_0\Subset A$ of positive radius centered at $z_*$
such that $H(A_0)\subset V$ for all nearby pairs. Since
$K=\sigma\circ\tau\circ H$ on $A_0$ and, after shrinking the neighborhood,
$\tau(V)\subset U$, we obtain
\begin{equation}\label{eq:alg-local-approximation}
 \sup_{z\in A_0}\dist(K(z),\sigma(H(z)))\le C\delta^\theta.
\end{equation}

\medskip\noindent\emph{Step 3. Propagation of the estimate.}\enspace
Let $P$ be a reduced bihomogeneous polynomial of bidegree $(p,q)$
defining $\Gamma$. Since $P(H,\sigma\circ H)=0$ on $A_0$ and
$\|P\|$ is Lipschitz on $(\PP^1)^2$, \eqref{eq:alg-local-approximation} gives
$\|P(H,K)\|\le C\delta^\theta$ on $A_0$.
If $P(H,K)\equiv0$, there is nothing to prove. In particular, by the
identity theorem, we may assume that $0<\delta\le1$.

Choose $R'<1$ such that $A_0\cup\overline{\D}_R\subset\D_{R'}$.
By the curvature formula, we have
$\ddc\log\|P(H,K)\|\ge-pH^*\omega-qK^*\omega$.
Since the spherical derivatives of $H,K$ are uniformly bounded on
$\D_{R'}$ after shrinking the compact-open neighborhood, the function
$u(z):=\log\|P(H(z),K(z))\|+C_0|z|^2$ is subharmonic on $\D_{R'}$
for some uniform constant $C_0>0$.

Moreover, we have $u\le C_1$ on $\D_{R'}$ and
$u\le C_1+\theta\log\delta$ on $A_0$. Let $\eta$ be the harmonic
measure of $\partial A_0$ in $\D_{R'}\setminus A_0$, extended by one on
$A_0$.
By the two-constants principle, as in Step 2 of the proof of
Lemma \ref{lem:isol}, we have
$u\le C_1+\theta\eta\log\delta$.
Since $h_*:=\min_{\overline{\D}_R}\eta>0$, we obtain
\[
 \sup_{|z|\le R}\|P(H(z),K(z))\|\le C\delta^{\theta h_*}.
\]
Applying Lemma \ref{lem:fiber-distance}, we obtain the conclusion with
$\xi:=\theta h_*/q$.
\end{proof}

\section{Zariski non-density of joint orbits}\label{sec:orbit}

In this section, we combine the results of Sections
\ref{sec:statistics}--\ref{sec:rigidity} to show that the joint orbit of
the two marked points approaches a forward-invariant algebraic curve
at an exponential rate. We then prove that the joint orbit eventually
belongs to this curve.

\subsection{Exponential approximation by algebraic correspondences}\label{sec:exp}

We first construct suitable rescalings of the orbit maps. For rescalings
of bifurcation measures in related settings, see \cite{BE09,Ber23,Ga23,JX23b}.
To establish normality, we use the following consequence of Montel's theorem.

\begin{lemma}\label{lem:normal}
Let $\nu$ be a probability measure on $\PP^1$ with continuous local
potentials and let $h_j\colon U\to\PP^1$ be holomorphic maps on a plane
domain $U$. Assume that there exists $0\le\eta<1$ such that
$\int_U h_j^*\nu\le\eta$ for every $j$. Then $(h_j)$ is a normal family on $U$.
\end{lemma}

\begin{proof}
Since $\nu$ has no atoms, there exists $\varepsilon>0$ such that every
spherical ball of radius $\varepsilon$ has $\nu$-mass less than
$(1-\eta)/2$. By the change-of-variables formula (and the absence of atoms
if $h_j$ is constant), we have $\nu(h_j(U))\le\eta$. Hence the complement
of $h_j(U)$ has $\nu$-mass at least $1-\eta$ and contains three points with
pairwise distances at least $\varepsilon$. The conclusion follows from
the extended Montel theorem (see, e.g., \cite[\S5]{Zal75} and
\cite[\S2.2]{Ber06}).
\end{proof}

We work with the shifted marked points and the coordinates of
Section \ref{sec:coords}.

\begin{lemma}\label{lem:expcurve}
Suppose that the hypotheses of Proposition \ref{prop:cancel} hold
at $0$ and that $f_0$ is non-exceptional. Set
$x_n:=X_{a,n}(0)$ and $y_n:=X_{b,n}(0)$. Then there exist
a reduced algebraic curve $\Gamma\subset(\PP^1)^2$ with finite
coordinate projections, such that $F_0(\Gamma)\subseteq\Gamma$,
and constants $C,\lambda>0$ such that, for all sufficiently large $n$,
we have
\begin{equation}\label{eq:expcurve}
 \dist(y_n,\Gamma_{x_n})\le Ce^{-\lambda n}.
\end{equation}
\end{lemma}

\begin{proof}
For a sequence of positive radii $r_n\to0$ to be chosen below,
let $A_n,B_n$ be as in Proposition \ref{prop:cancel} and set
\[
 H_n(w):=X_{a,n}(r_nwe_r)\quad\text{and}\quad
 K_n(w):=X_{b,n}(r_nwe_r).
\]
We choose the radii so as to ensure normality of both families and
non-constancy of their limit maps along a sequence of times with sublinear gaps.

\medskip\noindent\emph{Step 1. Choice of the rescaling radii and good times.}\enspace
Fix $\eta>0$ such that $\eta\max\{1,c\}<1/4$ and a smooth radial
function $\psi\in C_c^\infty(\D_2)$, nonincreasing in the radius,
with $0\le\psi\le1$ and $\psi=1$ on $\D$.
For small $s>0$, set $I(s):=\int\psi(v/s)\,d\alpha_r(v)$.
The function $I$ is continuous and nondecreasing. Since
$\alpha_r(\D_s)\le I(s)\le\alpha_r(\D_{2s})$, by Lemma
\ref{lem:linemass}~\textup{(ii)} we have
$I(s)=s^{(\log d)/L+o(1)}$ as $s\to0$.
For every sufficiently large $n$, we can thus choose $r_n\to0$
satisfying $I(r_n)=\eta d^{-n}$. In particular, we have
\begin{equation}\label{eq:normalized-radius}
 A_n(\psi)=\eta\qquad\text{and}\qquad r_n=e^{-Ln+o(n)}.
\end{equation}

Fix an integer $q\ge1$ such that $qL>\log 8$. We call $n$ a
\emph{good time} if $r_{n+q}\le r_n/8$. At every good time,
since $\psi(v/r_{n+q})$ is supported in $\D_{r_n/4}$, we have
\begin{equation}\label{eq:good-mass}
 A_n(\D_{1/4})\ge d^n I(r_{n+q})=\eta d^{-q}.
\end{equation}
Moreover, the good times have sublinear gaps. Indeed, fix $0<\delta<1$
and set $k:=\lfloor\delta N/q\rfloor$. If $[(1-\delta)N,N]$
contains no good time, then $r_{N-kq}/r_N\le8^k$.
By \eqref{eq:normalized-radius}, we obtain
\[
 L\delta N+o(N)=\log\frac{r_{N-kq}}{r_N}
 \le k\log 8\le\frac{\delta N}{q}\log 8,
\]
which contradicts the choice of $q$ for $N$ sufficiently large.
Since $\delta$ is arbitrary, denoting by $j(N)$ the last good time
not exceeding $N$, we obtain
\begin{equation}\label{eq:good-gaps}
 N-j(N)=o(N).
\end{equation}

\medskip\noindent\emph{Step 2. Normality and limit pairs.}\enspace
By Lemma \ref{lem:freeze}, applied with $h(w):=r_nwe_r$ and $t_0=0$,
and \eqref{eq:normalized-radius}, there exist constants $C,\gamma>0$
such that
\[
 \|H_n^*m_0-A_n\|_{-2,\D_2}+\|K_n^*m_0-B_n\|_{-2,\D_2}
 \le Ce^{-\gamma n}.
\]
Combining this estimate with Proposition \ref{prop:cancel}, up to
changing $C$ and decreasing $\gamma$, we obtain
\begin{equation}\label{eq:approximate-pullbacks}
 \|K_n^*m_0-cH_n^*m_0\|_{-2,\D_2}\le Ce^{-\gamma n}.
\end{equation}
In particular, by \eqref{eq:normalized-radius}, we have
$(H_n^*m_0)(\psi)=\eta+o(1)$ and $(K_n^*m_0)(\psi)=c\eta+o(1)$.
By the choice of $\eta$ and $\psi$, both pullbacks have mass at most
$1/2$ on $\D$ for all sufficiently large $n$. Hence, by Lemma
\ref{lem:normal}, both families are normal on $\D$.

Let $(H,K)$ be a limit pair of $(H_n,K_n)$ along good times.
By \eqref{eq:approximate-pullbacks} and the continuity of the pullbacks
of $m_0$ under locally uniform convergence, we have $K^*m_0=cH^*m_0$.
Fix $\phi\in C_c^\infty(\D_{1/2})$ with $0\le\phi\le1$ and
$\phi=1$ on $\D_{1/4}$. By Lemma \ref{lem:freeze} and
\eqref{eq:good-mass}, at good times we have
\[
 (H_n^*m_0)(\phi)\ge A_n(\phi)-Ce^{-\gamma n}
 \ge\eta d^{-q}-Ce^{-\gamma n}.
\]
Passing to the limit, we obtain $(H^*m_0)(\phi)\ge\eta d^{-q}>0$.
Thus both $H$ and $K$ are non-constant and we have
\begin{equation}\label{eq:limit-pullbacks}
 K^*m_0=cH^*m_0\ne0.
\end{equation}

\medskip\noindent\emph{Step 3. Exponential approximation.}\enspace
By normality, the set of limit pairs along good times is compact in
the compact-open topology. By \eqref{eq:limit-pullbacks}, we can apply
Proposition \ref{prop:alg} to each such pair, with proportionality
constant $c$ and $R=1/2$.
We cover this compact set by finitely many of the neighborhoods given
by Proposition \ref{prop:alg}. Their union contains $(H_n,K_n)$ for
every sufficiently large good time $n$. Let $\Gamma$ be the reduced
union of the corresponding curves and $\xi>0$ the minimum of the
corresponding exponents. Both projections of $\Gamma$ are finite and
$F_0(\Gamma)\subseteq\Gamma$.
Since $(H_n(0),K_n(0))=(x_n,y_n)$, by Proposition \ref{prop:alg} and
\eqref{eq:approximate-pullbacks}, we obtain, at every sufficiently large
good time $n$, $\dist(y_n,\Gamma_{x_n})\le Ce^{-\gamma\xi n}$.
Let $M\ge1$ be a Lipschitz constant for $f_0$. Since
$f_0(\Gamma_x)\subseteq\Gamma_{f_0(x)}$, we have
$\dist(y_{n+1},\Gamma_{x_{n+1}})\le M\dist(y_n,\Gamma_{x_n})$.
Iterating from the last good time $j(N)$ and using \eqref{eq:good-gaps},
we obtain
\[
 \dist(y_N,\Gamma_{x_N})\le CM^{N-j(N)}e^{-\gamma\xi j(N)}
 =e^{-\gamma\xi N+o(N)}.
\]
This proves \eqref{eq:expcurve} for any $0<\lambda<\gamma\xi$.
\end{proof}

\subsection{\texorpdfstring{From proximity to an exact orbit relation}{From proximity to an exact orbit relation}}\label{sec:disc}

We now use the avoidance of discriminant values and the expansion along the
second marked orbit to show that the joint orbit eventually belongs to
the curve given by Lemma \ref{lem:expcurve}.

\begin{proposition}\label{prop:orbit}
Under the hypotheses of Lemma \ref{lem:expcurve}, assume in addition
that $a$ satisfies the conclusion of Corollary \ref{lem:avoid} at $0$.
Let $\Gamma$ be a curve given by Lemma \ref{lem:expcurve}.
Then $(x_n,y_n)\in\Gamma$ for every sufficiently large $n$.
In particular, the joint forward orbit of $(a(0),b(0))$ is not
Zariski dense in $(\PP^1)^2$.
\end{proposition}

\begin{proof}
Let $P$ be a reduced equation of $\Gamma$ of bidegree $(p,q)$.
We first show that there exists $B>0$ such that, for all sufficiently
large $n$ and all distinct $w,w'\in\Gamma_{x_n}$, we have
\begin{equation}\label{eq:orbit-fiber-separation}
 \dist(w,w')\ge n^{-B}.
\end{equation}
This is vacuous if $q=1$. If $q\ge2$, set
$\Delta(X):=\operatorname{Disc}_Y P(X,Y)$. As observed in Section
\ref{sec:targets}, $\Delta$ is a non-zero binary form whose zero set is
$\mathcal B(\Gamma)$. Factoring $\Delta$ into linear factors and applying
Corollary \ref{lem:avoid}, we obtain $|\Delta(X_n)|\ge C^{-1}n^{-B_1}$
for some $B_1>0$ and unit lifts $X_n$ of $x_n$. Using the factorization in the proof of Lemma \ref{lem:fiber-distance} and the estimate $|A_{X_n}|\asymp1$, we have
\[
 |\Delta(X_n)|\asymp\prod_{i<j}[w_i,w_j]^2,
\]
where $w_1,\ldots,w_q$ are the roots over $x_n$, counted with multiplicity.
Since each chordal distance is at most one, this gives
\eqref{eq:orbit-fiber-separation} for a suitable $B>0$.

For every sufficiently large $n$, choose $z_n\in\Gamma_{x_n}$ closest
to $y_n$ and set $e_n:=\dist(y_n,z_n)$. By \eqref{eq:expcurve}, we have
$e_n\le Ce^{-\lambda n}$. By the forward invariance of $\Gamma$, both
$f_0(z_n)$ and $z_{n+1}$ belong to $\Gamma_{x_{n+1}}$. Moreover, since
$f_0$ is Lipschitz, we have
\[
 \dist(f_0(z_n),z_{n+1})\le Ce_n+e_{n+1}\le Ce^{-\lambda n}.
\]
By \eqref{eq:orbit-fiber-separation}, it follows that
$z_{n+1}=f_0(z_n)$ for every sufficiently large $n$.

Set $D_n:=\|Df_0(y_n)\|$. By Proposition \ref{prop:rows}~\textup{(i)}, we have $D_n=p_{b,n+1}/p_{b,n}=e^{o(n)}$. Since $e_n\le Ce^{-\lambda n}$, it follows that $e_n/D_n\to0$.
By a first-order Taylor expansion in spherical charts, we have
$e_{n+1}\ge(D_n-Ce_n)e_n$, with $C$ independent of $n$.
Since $L>0$, there exists $N$ such that
$e_{n+1}\ge e^{-L/2}D_ne_n$ for every $n\ge N$. Iterating, we obtain
\[
 e_n\ge e_N e^{-(n-N)L/2}\frac{p_{b,n}}{p_{b,N}}.
\]
By Proposition \ref{prop:rows}~\textup{(i)}, the factor multiplying $e_N$
is $e^{Ln/2+o(n)}$ and tends to infinity. Since $(e_n)$ is bounded,
we have $e_N=0$. Thus, by forward invariance, we have
$(x_n,y_n)\in\Gamma$ for all sufficiently large $n$. The full joint orbit is contained in the union of
$\Gamma$ and a finite set, which concludes the proof.
\end{proof}

\section{Proofs of the main results}\label{sec:proofs}

\subsection{Proof of Theorem \ref{thm:rate}}\label{sec:power}
\medskip\noindent\textbf{Step 1. Choice of coordinates.}\enspace
By Proposition \ref{prop:rows}~\textup{(ii)} and \eqref{eq:shifted-products},
$\mu$ has pointwise dimension $r\log d/L(t)$ at
$\mu$-almost every $t\in H$.
Write $B(t,u)$ for a ball in the fixed atlas of Section \ref{sec:coords}
and $B'(t,u)$ for a ball in the coordinates of the hypothesis.
For some $C>1$ depending on $t$ and all sufficiently small $u>0$,
we have $B(t,u)\subset B'(t,Cu)\subset B(t,C^2u)$.
Since $\mu(B(t,C^2u))/\mu(B(t,u))=u^{o(1)}$, applying \eqref{eq:rate}
to $B'(t,Cu)$ gives, in the fixed chart,
\[
 |\nu-c_t\mu|(B(t,u))\le C'_t u^{\alpha_t/2}\mu(B(t,u))
\]
for all sufficiently small $u>0$ and $\mu$-almost every $t\in H$.

\medskip\noindent\textbf{Step 2. Common typical parameters.}\enspace
By the previous estimate and the Besicovitch differentiation theorem,
for $\mu$-almost every $t\in H$, we have
\[
 \frac{d\nu}{d(\mu+\nu)}(t)
 =\lim_{u\to0}\frac{\nu(B(t,u))}{(\mu+\nu)(B(t,u))}
 =\frac{c_t}{1+c_t}>0.
\]
In particular, $\nu\ne0$ and $\mu|_H\ll\nu$.

We now apply the common shift of Section \ref{sec:restarts} to both tuples.
By \eqref{eq:shifted-products}, the mixed measures associated to the
shifted tuples are $d^{rQ}\mu$ and $d^{rQ}\nu$, so the null sets, pointwise
dimensions and the estimate of Step 1 are unchanged.
Since $\mu|_H\ll\nu$, for $\mu$-almost every $t\in H$, the conclusions of
Proposition \ref{prop:rows} hold for both shifted tuples and the shifted
point $a$ satisfies the conclusion of Corollary \ref{lem:avoid}.

\medskip\noindent\textbf{Step 3. A global dynamical relation and proportionality.}\enspace
By Step 2 and the non-exceptionality assumption on $H$, the hypotheses
of Proposition \ref{prop:orbit} are satisfied at $\mu$-almost every
$t\in H$. Hence the joint orbit of the shifted marked points is not
Zariski dense. The same therefore holds for the joint orbit of $a$ and $b$, since both points were shifted by the same iterate $Q$.

Since $\mu,\nu\ne0$, both $T_a$ and $T_b$ are non-zero.
As $\mu(H)>0$ and $\mu$ gives no mass to proper analytic subsets of $S$, Proposition \ref{prop:periodic} gives a
dynamical relation between $a$ and $b$ and $T_b=\kappa T_a$
on $S$, for some $\kappa\in\mathbb Q_{>0}$. Wedging with $T_*$ gives $\nu=\kappa\mu$ on $S$.
This proves \textup{(i)} and \textup{(ii)}.

\medskip\noindent\textbf{Step 4. Identification of the proportionality constant.}\enspace
Let $t\in\supp\mu$ satisfy \eqref{eq:rate}. Substituting $\nu=\kappa\mu$
in \eqref{eq:rate} and dividing by $\mu(B(t,u))$, we obtain
$|\kappa-c_t|\le C_tu^{\alpha_t}$. Letting $u\to0$ gives \textup{(iii)}.

\subsection{Proof of Theorem \ref{thm:main}}\label{sec:critical-cancellation}
We first prove \textup{(i)} $\Rightarrow$ \textup{(iii)}, together with
the last assertion of the theorem. Let $\xi$ be a marked critical point
among $s_1,\ldots,s_{h-1},a,b$. By \textup{(i)}, we have $T_\xi\ne0$.

\medskip\noindent\textbf{Step 1. The case of maximal degree.}\enspace
Assume $h=r$, so that $W=T_*$. Since every exceptional map is
postcritically finite, every exceptional parameter belongs to one of the
analytic sets $\{X_{\xi,i}=X_{\xi,j}\}$, with $0\le i<j$. Each of these
sets is proper, since $X_{\xi,i}\equiv X_{\xi,j}$ would imply $T_\xi=0$,
and has zero $\mu$-measure by Section \ref{sec:activity}.
Hence, their union has zero $\mu$-measure.

By \textup{(i)}, \eqref{eq:rate} holds with $c_t=c$, $\alpha_t=1$ and
$C_t=0$ on the complement of this union in $U$, which has positive
$\mu$-measure. Theorem \ref{thm:rate} thus gives a dynamical relation
with the asserted fiber properties and $T_b=cT_a$ on $S$, with
$c\in\mathbb Q_{>0}$.

\medskip\noindent\textbf{Step 2. The case of lower degree.}\enspace
Assume $h<r$. Since the Euclidean trace of $W\wedge T_a$ is a positive
sum of coordinate traces, we can choose a relatively compact coordinate
polydisk $D\times B\subset U$, with $\dim D=h$, such that
$W\wedge T_a\wedge\pi_B^*dV_B\ne0$, where $\pi_B$ is the projection onto
$B$ and $dV_B$ is Euclidean volume on $B$.

For each $\lambda\in B$, denote by $W_\lambda,T_{a,\lambda},T_{b,\lambda}$
the corresponding wedge product and activity currents for the family restricted
to $D\times\{\lambda\}$, and set
\[
 \mu_\lambda:=W_\lambda\wedge T_{a,\lambda}
 \qquad\text{and}\qquad
 \nu_\lambda:=W_\lambda\wedge T_{b,\lambda}.
\]
By continuity of the potentials of the activity currents and
Bedford--Taylor continuity (see Section \ref{sec:activity}), the maps
$\lambda\mapsto\mu_\lambda$ and $\lambda\mapsto\nu_\lambda$ are weakly continuous. Moreover, for all $\phi\in C_c^\infty(D)$ and
$\chi\in C_c^\infty(B)$, we have
\begin{equation}\label{eq:slice-fubini}
 \int_{D\times B}\phi(z)\chi(\lambda)\,W\wedge T_a\wedge\pi_B^*dV_B
 =\int_B\chi(\lambda)\mu_\lambda(\phi)\,dV_B(\lambda),
\end{equation}
and the analogous identity for $T_b$ and $\nu_\lambda$.
Indeed, the identity holds for the smooth approximants in
\eqref{eq:activity-approximation} by Fubini's theorem. By Bedford--Taylor
continuity, their wedge products converge weakly on $D\times B$, and the
corresponding measures on the slices converge weakly, uniformly for
$\lambda$ in compact subsets of $B$, since the potentials converge
locally uniformly on $D\times B$. Passing to the limit gives
\eqref{eq:slice-fubini}.

Since $W\wedge T_b=c\,W\wedge T_a$ on $D\times B$, by
\eqref{eq:slice-fubini} and weak continuity we obtain
$\nu_\lambda=c\mu_\lambda$ for every $\lambda\in B$. Moreover, by the
choice of the polydisk and \eqref{eq:slice-fubini}, the set
$B':=\{\lambda\in B:\mu_\lambda\ne0\}$ is non-empty and open.

For every $\lambda\in B'$, the restriction of $\xi$ to the slice is a
marked critical point with non-zero activity current. Applying Step 1
to the restricted family on $D\times\{\lambda\}$, we obtain a dynamical
relation whose fibers are finite unions of curves. Since these fibers
are algebraic by Chow's theorem, the joint orbit of $a,b$ is not
Zariski dense at any parameter in $D\times B'$.

Since $D\times B'$ is a non-empty open subset of $S$, Proposition
\ref{prop:periodic} applies (by Baire's theorem) and gives a global dynamical relation with the asserted
fiber properties and $T_b=\kappa T_a$ on $S$ for some
$\kappa\in\mathbb Q_{>0}$. Wedging with $W$ and using \textup{(i)},
we obtain $\kappa=c$.

\medskip\noindent\textbf{Proof of \textup{(iii)} $\Rightarrow$ \textup{(ii)}.}
By the non-vanishing assumption, $T_a$ and $T_b$ are non-zero.
The existence of a dynamical relation implies the hypothesis of
Proposition \ref{prop:periodic}, as explained after its statement.
Part \textup{(ii)} of that proposition gives the desired proportionality.

\medskip\noindent\textbf{Proof of \textup{(ii)} $\Rightarrow$ \textup{(i)}.}
Since $W\wedge T_a\ne0$ on $S$, wedging the identity in \textup{(ii)}
with $W$ gives \textup{(i)} with $U=S$.

\section{Examples}\label{sec:examples}

\begin{example}\label{ex:ratio}
On the parameter line, take $g_t(z):=z^2-t^2$,
$f_t:=g_t^2=g_t\circ g_t$, $a(t):=t$, and $b(t):=0=g_t(a(t))$.
Both marked points are critical for $f_t$. Since the iterates of $f_t$
are the even iterates of $g_t$, their activity currents agree with the
corresponding currents for $g_t$. Thus $T_b=2T_a$. The escape rate of $a$
under $g_t$ vanishes at $t=0$ and is positive for large real $t$, so
$T_a\ne0$ by the minimum principle.

Here $d=4$, and the graph $y=g_t(x)$ has bidegree $(2,1)$. Since $f_t$
commutes with $g_t$, this graph is invariant under $F_t$ and contains
$(a(t),b(t))$. There is no persistent equality $f_t^m(a)=f_t^n(b)$,
since it would equate an even and an odd iterate of $a$ under $g_t$,
which is impossible at escaping parameters.
\end{example}

\begin{example}\label{ex:power}
On a bidisk about $0$ with coordinates $u,v$, take
\[
 f(z):=z^d,\qquad s:=e^u,\qquad a:=e^v,\qquad b:=e^{u+v}.
\]
The potentials of the activity currents are $(\Re u)^+$, $(\Re v)^+$ and
$(\Re(u+v))^+$, where $x^+:=\max(x,0)$. The last two agree on
$\supp T_s=\{\Re u=0\}$. Thus we have
\[
 T_s\wedge(T_b-T_a)=\ddc\big[((\Re(u+v))^+-(\Re v)^+)T_s\big]=0.
\]
The wedge product $T_s\wedge T_a$ is non-zero by separation of variables.
On the other hand, since $\supp T_a=\{\Re v=0\}$ and
$\supp T_b=\{\Re(u+v)=0\}$ are distinct, the currents $T_a$ and $T_b$
are non-zero and not proportional.

Proposition \ref{prop:periodic}~\textup{(ii)} and the observation following
its statement rule out a dynamical relation between $a$ and $b$.
Thus the non-exceptionality assumption in Theorem \ref{thm:rate} is
necessary even when the two mixed measures are equal.
\end{example}

Since $T_i\wedge T_i=0$ for $r\ge2$, a mixed wedge product vanishes whenever
a marked point is repeated. The following example shows that both mixed wedge products can vanish without $a$ and $b$ being dynamically related, even when all the marked points are distinct critical points with non-zero activity currents.

\begin{example}\label{ex:zero}
On the bidisk $\{|u-9|<1,\ |v|<4\}$, consider the quartic family
\[
 f_{u,v}(z):=u(z^4-4z+v),\qquad s:=1,\quad a:=\zeta,\quad b:=\zeta^2,
\]
where $\zeta$ is a primitive cube root of unity. All three marked points
are critical.

For $\xi^3=1$, we have $f_{u,v}(\xi)=u(v-3\xi)$, so that
$|f_{u,v}(\xi)|>4$ whenever $|v-3\xi|>1/2$. Since
\[
 |f_{u,v}(z)|\ge8(|z|^4-4|z|-4)\ge4|z|^4
\]
for $|z|\ge4$, the orbit of $\xi$ escapes locally uniformly on
$\{|v-3\xi|>1/2\}$. Hence $\supp T_\xi\subseteq\{|v-3\xi|\le1/2\}$.
The three supports are thus pairwise disjoint. Moreover, at least two
critical orbits escape at every parameter, so every map in the family
is non-exceptional.

The escape rate $G_\xi$ of $\xi$ is a non-negative potential of $T_\xi$.
It vanishes at $v=3\xi+\xi/u$, where $\xi$ is fixed, and is positive
at $v=0$. By the minimum principle, we have $T_\xi\ne0$.

The disjointness of the supports gives $T_s\wedge T_a=T_s\wedge T_b=0$.
On the other hand, $T_a$ and $T_b$ are not proportional, so Proposition
\ref{prop:periodic}~\textup{(ii)} and the observation following its statement
rule out a dynamical relation between $a$ and $b$.
\end{example}

\begin{example}\label{ex:forward}
For $t\in\C$, take $f_t(z):=(z^2-1)^2+t$, $a:=1$ and $b:=-1$.
These are critical points and $f_t(a)=f_t(b)=t$, so $T_a=T_b$.
The escape rate of $a$ vanishes at $t=1$ and is positive for large
positive real $t$, so $T_a\ne0$ by the minimum principle.
The union of the diagonal and the graph $y=-x$ defines a dynamical
relation between $a$ and $b$.

Suppose that a dynamical relation $X$ between $a$ and $b$ satisfies
$F(X)=X$. By the identity theorem, we can choose a large positive real
$t$ for which $X_t$ is proper and the orbit of $a$ escapes.

Since $F_t(X_t)=X_t$, the finite map $F_t$ permutes the irreducible
components of $X_t$. Let $C$ be a component containing $(1,-1)$ and
let $k$ be its period. The points $F_t^{nk}(1,-1)$, $n\ge1$, are
infinitely many distinct points belonging both to $C$ and to the
diagonal. Since $X_t$ is proper, $C$ is an irreducible curve and hence coincides with the diagonal, contradicting $(1,-1)\in C$.

Thus the condition $F(X)\subseteq X$ in the definition of a dynamical
relation cannot be strengthened to $F(X)=X$.
\end{example}

\end{document}